\documentclass[12pt,authoryear]{elsarticle}
\journal{}

\makeatletter
\def\ps@pprintTitle{\let\@oddhead\@empty\let\@evenhead\@empty\def\@oddfoot{\hfill\thepage}\let\@evenfoot\@oddfoot}
\makeatother

\usepackage[T1,OT1]{fontenc}
\DeclareTextAccentDefault{\k}{T1}
\usepackage{amsmath,amssymb,amsfonts,amsthm,graphicx}
\usepackage[bookmarksnumbered,colorlinks=true]{hyperref}
\usepackage[labelfont=bf]{caption}

\usepackage{xurl}
\providecommand{\doi}[1]{\href{https://doi.org/#1}{\nolinkurl{doi:#1}}}

\usepackage{appendix}
\usepackage{dsfont}
\usepackage{enumitem}
\usepackage{mathtools}
\usepackage{float}
\usepackage{xcolor}
\usepackage{booktabs}
\usepackage[l3]{csvsimple}
\usepackage{pgfmath}
\usepackage{longtable}
\usepackage{multirow}
\usepackage{geometry}
\usepackage{etoolbox}
\patchcmd{\emailauthor}{ (#2)}{}{}{}

\numberwithin{equation}{section}
\numberwithin{table}{section}
\numberwithin{figure}{section}

\theoremstyle{plain}
\newtheorem{theorem}{Theorem}[section]
\newtheorem{proposition}[theorem]{Proposition}

\newtheorem{corollary}[theorem]{Corollary}

\theoremstyle{definition}

\newtheorem{remark}{Remark}[section]

\newcommand{\N}{\mathbb{N}}
\newcommand{\R}{\mathbb{R}}
\newcommand{\Z}{\mathbb{Z}}
\newcommand{\PP}{\mathsf{P}}
\newcommand{\EE}{\mathsf{E}}

\newcommand{\OO}{\mathcal O}

\newcommand{\leqdef}{\coloneqq}

\newcommand{\rd}{\mathrm{d}}

\newcommand{\e}{\varepsilon}
\newcommand{\Med}{\operatorname{Med}}
\newcommand{\Sk}{\operatorname{Skellam}}
\newcommand{\Pois}{\operatorname{Poisson}}
\newcommand{\Unif}{\operatorname{Uniform}}

\allowdisplaybreaks

\begin{document}

\begin{frontmatter}

\title{Robust estimation for the difference parameter of the\\ Skellam distribution\vspace{-1mm}}

\author[a1]{Mahuzon A.\ Denakpo}\emailauthor{mahuzon.abdon.denakpo@uqtr.ca}{Denakpo}
\author[a1]{Fr\'ed\'eric Ouimet\vspace{-2mm}}\emailauthor{frederic.ouimet2@uqtr.ca}{Ouimet}

\address[a1]{Universit\'e du Qu\'ebec \`a Trois-Rivi\`eres, Trois-Rivi\`eres, QC G8Z 4M3, Canada\vspace{-5mm}}

\begin{abstract}
We propose two robust alternatives to the sample mean for estimating the Skellam difference parameter $\mu = \lambda_1 - \lambda_2$ in the presence of outliers. Both estimators add independent $\Unif(0,1)$ noise to each observation and correct the resulting sample median for the effects of jittering and skewness. One uses the known variance $\sigma^2 = \lambda_1 + \lambda_2$, while the other estimates it from the interquartile range of the jittered sample. To derive the correction, we expand the Skellam probability mass function around the normal density with matching mean and variance as $\sigma^2 \to \infty$. Summing this expansion yields a distribution-function expansion, a refined continuity correction and an explicit approximation to the median after jittering. Numerical experiments illustrate the accuracy of these approximations. Both robust estimators can substantially reduce estimation error in the presence of large outliers, with only a modest loss of precision relative to the sample mean on clean data. The \textsf{R} script for the numerical experiments is publicly available to facilitate reproducibility.
\end{abstract}

\begin{keyword}
continuity correction \sep Gaussian approximation \sep local limit theorem \sep median \sep robust estimation \sep Skellam distribution
\MSC[2020]{Primary: 60F05; Secondary: 62E20, 62F12, 62F35, 62E15}
\end{keyword}

\end{frontmatter}

\section{Introduction}\label{sec:intro}

The Skellam distribution \citep{skellam1946frequency} is the law of the difference $N_1 - N_2$ of two independent Poisson random variables $N_1 \sim \Pois(\lambda_1)$ and $N_2 \sim \Pois(\lambda_2)$, $\lambda_1,\lambda_2 > 0$. It is a natural model for signed count differences when the two counts can be modeled as independent Poisson variables. Examples include differences in clinical event counts before and after treatment, goal differences in football, and changes in hospital occupancy due to admissions and discharges. In radiation detection, the net count is obtained by subtracting a background count from the total count measured over an equal duration \citep[p.~94, Eq.~(3.58)]{knoll2000radiation}. In the parameterization used in this paper, the parameter of interest is the expected difference $\mu = \lambda_1 - \lambda_2$, while the variance is $\sigma^2 = \lambda_1 + \lambda_2$. Equivalently, $\lambda_1 = (\sigma^2 + \mu)/2$ and $\lambda_2 = (\sigma^2 - \mu)/2$, with $\sigma^2 > |\mu|$. This mean-variance parameterization makes the Skellam family a convenient setting for studying normal approximations that match the first two moments exactly and for designing estimators that target $\mu$ directly.

The literature on Skellam models includes both inference theory and applications. Inference for the univariate Skellam distribution, including maximum likelihood estimation, method-of-moments estimation, likelihood ratio testing and applications, is discussed by \citet{alzaid2010poisson}. Bayesian modeling of paired count differences, including dental count data before and after treatment and a zero-inflated extension, is developed by \citet{karlis2006bayesian}. Applications to football goal differences are studied by \citet{karlis2009football}, while \citet{shahtahmassebi2016generalized} propose a generalized Skellam model for football goal differences with more flexible tail behavior. Two bivariate extensions based on common-shock constructions were proposed by \citet{genest2014bivariate}, and \citet{aissaoui2017second} subsequently studied moment and maximum likelihood inference for these bivariate Skellam models. In the time-series literature, \citet{barndorffnielsen2012integer} develop integer-valued L\'{e}vy processes, including processes built from differences of subordinators, for low-latency financial econometrics, \citet{koopman2017intraday} propose dynamic and modified Skellam models for high-frequency discrete price changes, and \citet{alomani2018skellam} introduce a Skellam GARCH model for signed integer-valued time series with conditional heteroskedasticity. Related probabilistic and applied directions include the Skellam approximation theory for differences of Poisson-like counts by \citet{gan2018approximation}, the Skellam-type processes and time-changed extensions of \citet{gupta2020skellam}, the Poisson-Skellam regularization and conditional random field model for photon-limited Poisson image denoising of \citet{zhang2021poissonskellam}, the generalized Skellam autoregressive models for forecasting signed integer-valued time series of \citet{carallo2024generalized}, and the Skellam-based stochastic EM approach of \citet{rave2025skellam} for reconstructing unobserved incoming and outgoing ICU patient counts from occupancy data. The retrospective review of \citet{tomy2022retrospective}, the broader survey of integer-valued models by \citet{karlis2023models} and the Stata implementation of Skellam distribution and regression estimation by \citet{verardi2024estimating} show that Skellam-type distributions are now part of a wider toolkit for integer-valued data.

Most of the above work concerns likelihood inference, Bayesian modeling, regression, dependence modeling or time-series dynamics. Using only elementary analytic tools, we refine the asymptotic normality result of \citet{fisz1953limiting} by deriving explicit asymptotic expansions for the Skellam probability mass function (pmf) and cumulative distribution function (cdf). We then use these expansions to calibrate a robust estimator of $\mu = \lambda_1 - \lambda_2$. This calibration must account for discreteness and skewness, both of which can affect the median even when the normal approximation is accurate on the scale $\sigma$. To obtain a continuous cdf, we add an independent $\Unif(0,1)$ random variable before taking the median, as in the jittered-median expansions of \citet{coeurjolly2020jittered} for the Poisson distribution and \citet{ouimet2023refined} for the negative binomial distribution. \citet{maronna2021optimal} used similarly smoothed medians for robust estimation from count data.

The robust-estimation motivation is related to the broader literature on mean estimators that remain stable under weak moment assumptions and heavy tails. Examples include the PAC-Bayesian M-estimators of \citet{catoni2012challenging} and the sub-Gaussian mean estimator of \citet{lugosi2019subgaussian}, which is based on a multivariate median-of-means construction. The estimator studied here is more specialized. It is not designed to be distribution-free; instead, it uses the skewness and lattice corrections of the Skellam family to estimate the signed difference parameter of the underlying Skellam distribution when the sample may contain a small fraction of large outliers.

The rest of the paper is organized as follows. Section~\ref{sec:notation} introduces the parameterization $(\sigma^2,c)$, records the Skellam pmf and fixes the normal and Hermite notation used throughout. Section~\ref{sec:LLT} proves the local limit expansion for the Skellam pmf $p_{\sigma^2,c}(k)$ by combining a convolution representation with Stirling's formula and Gaussian moment calculations. Section~\ref{sec:cdf} sums the local expansion to obtain distribution-function approximations and a refined continuity correction. Section~\ref{sec:jittered.median} studies the asymptotics of the median of a Skellam random variable jittered by an independent $\Unif(0,1)$ random variable and derives the centering term $1/2 - (\lambda_1 - \lambda_2)/(6(\lambda_1 + \lambda_2))$. Section~\ref{sec:robust.estimation} uses this centering to construct median-based estimators of $\lambda_1 - \lambda_2$ when $\sigma^2$ is known and when $\sigma^2$ is estimated from the data. Section~\ref{sec:simulations} reports deterministic and Monte Carlo experiments that evaluate the expansions and compare the robust estimators with the sample mean under clean and contaminated samples. Section~\ref{sec:summary.outlook} summarizes the main results and discusses possible extensions. \ref{app:reproducibility} provides a link to the \textsf{R} script used to generate the numerical results in Section~\ref{sec:simulations}.

\section{Notation and statement of the problem}\label{sec:notation}

Let $N_1$ and $N_2$ be independent Poisson random variables with means $\lambda_1 > 0$ and $\lambda_2 > 0$, respectively. We write
\[
K \leqdef N_1 - N_2 \sim \Sk(\lambda_1,\lambda_2).
\]
Throughout the paper, the asymptotic parameterization is
\begin{equation}\label{eq:param.sc}
\mu \leqdef \lambda_1 - \lambda_2, \qquad
\sigma^2 \leqdef \lambda_1 + \lambda_2, \qquad
c \leqdef \frac{\mu}{\sigma^2} \in (-1,1),
\end{equation}
so that
\[
\lambda_1 = \sigma^2\alpha, \qquad
\lambda_2 = \sigma^2\beta, \qquad
\alpha \leqdef \frac{1 + c}{2}, \qquad
\beta \leqdef \frac{1 - c}{2}.
\]
The parameter $\sigma^2$ is the variance of $K$ and $\mu = c\sigma^2$ is its mean. The distribution of $K$ is supported on all of $\Z$, and its pmf can be written as
\[
p_{\sigma^2,c}(k) \leqdef \PP(K = k)
= e^{-\sigma^2}\left(\frac{1 + c}{1 - c}\right)^{k/2} I_{|k|}\big(\sigma^2\sqrt{1 - c^2}\big), \qquad k \in \Z,
\]
where $I_{\nu}$ is the modified Bessel function of the first kind; see, e.g., \citet[p.~198, Eq.~(4.101)]{johnson2005univariate}. None of the proofs below uses asymptotic properties of $I_{\nu}$. We will return to the Bessel representation in Remark~\ref{rem:special.cases} to check the symmetric case ($c = 0$).

For $x \in \R$, write
\[
\delta_x \leqdef \frac{x - \mu}{\sigma}.
\]
For $v > 0$, let $\phi_v$ denote the centered normal density with variance $v$ and write $\phi \leqdef \phi_1$. We use
\[
\phi_v(x) = \frac{e^{-x^2/(2v)}}{\sqrt{2\pi v}}, \qquad
\Phi(x) \leqdef \int_{-\infty}^x \phi(y) \, \rd y, \qquad
\Psi(x) \leqdef 1 - \Phi(x).
\]
Write $\N \leqdef \{1,2,\ldots\}$ and $\N_0 \leqdef \{0\} \cup \N$. Let $H_j$ denote the probabilists' Hermite polynomials, defined by
\[
H_j(x) \leqdef (-1)^j e^{x^2/2}\frac{\rd^j}{\rd x^j}e^{-x^2/2}, \qquad j \in \N_0.
\]
The polynomials appearing in the local expansion of Theorem~\ref{thm:LLT.skellam} are
\[
H_3(x) = x^3 - 3x, \qquad H_4(x) = x^4 - 6x^2 + 3, \qquad H_6(x) = x^6 - 15x^4 + 45x^2 - 15.
\]

The distributional expansions in Sections~\ref{sec:LLT} to~\ref{sec:jittered.median} are taken as $\sigma^2 \to \infty$. Unless otherwise specified, the estimates are uniform for $c$ in compact subsets of $(-1,1)$; equivalently, for every fixed $c_0 \in (0,1)$, the constants implicit in $\OO_{c_0}(\cdot)$ are uniform over $|c| \leq c_0$.

\section{A local limit theorem for the Skellam distribution}\label{sec:LLT}

The first result is a local expansion of the Skellam pmf around the normal density with matching mean $\mu$ and variance $\sigma^2$. For fixed $c$, \citet[pp.~199--202]{fisz1955refinement} applied the local limit theorem for lattice sums of \citet[Ch.~IV, Theorem~5, Eq.~(56), p.~63]{esseen1945fourier}. Theorem~\ref{thm:LLT.skellam} corrects the erroneous second-order term in Fisz's expansion and bounds the remainder uniformly for $c$ in compact subsets of $(-1,1)$.

\begin{theorem}[Local limit theorem]\label{thm:LLT.skellam}
Fix $c_0 \in (0,1)$. As $\sigma^2 \to \infty$, uniformly for $|c| \leq c_0$ and for all $k \in \Z$ such that $|\delta_k| \leq \sigma^{1/3}$,
\begin{equation}\label{eq:LLT.ratio}
\frac{p_{\sigma^2,c}(k)}{\sigma^{-1}\phi(\delta_k)} = 1 + \frac{c}{6\sigma}H_3(\delta_k) + \frac{1}{\sigma^2}\left\{\frac{1}{24}H_4(\delta_k) + \frac{c^2}{72}H_6(\delta_k)\right\} + \OO_{c_0}\left(\frac{1 + |\delta_k|^9}{\sigma^3}\right).
\end{equation}
Moreover, for every fixed $M < \infty$, as $\sigma^2 \to \infty$, uniformly for $|c| \leq c_0$ and for all $k \in \Z$ such that $|\delta_k| \leq M$,
\begin{equation}\label{eq:LLT.log.ratio}
\begin{aligned}
\log\left(\frac{p_{\sigma^2,c}(k)}{\sigma^{-1}\phi(\delta_k)}\right)
&= \frac{c}{6\sigma}H_3(\delta_k) + \frac{1}{\sigma^2}\left\{\frac{1 - 3c^2}{24}\delta_k^4 + \frac{-1 + 2c^2}{4}\delta_k^2 + \frac{3 - 5c^2}{24}\right\} \\
&\qquad + \OO_{M,c_0}(\sigma^{-3}).
\end{aligned}
\end{equation}
In particular, for every fixed $M < \infty$, the remainder term in \eqref{eq:LLT.ratio} is $\OO_{M,c_0}(\sigma^{-3})$ uniformly over $|\delta_k| \leq M$ and $|c| \leq c_0$.
\end{theorem}

\begin{proof}[Proof of Theorem~\ref{thm:LLT.skellam}]
We first apply a uniform local expansion to each of the two Poisson probabilities in the convolution formula \eqref{eq:diagonal.sum} for the Skellam pmf. After bounding the tails, we approximate the resulting lattice sums by integrals and evaluate them using Gaussian moments to obtain \eqref{eq:LLT.ratio}. A Taylor expansion of the logarithm then gives \eqref{eq:LLT.log.ratio} for bounded $\delta_k$. Set $\gamma_0 \leqdef (1 - c_0)/2$. For $\gamma \in [\gamma_0,1 - \gamma_0]$, let $N \sim \Pois(\sigma^2\gamma)$. For each $n \in \N_0$, write
\[
w_n \leqdef \frac{n - \sigma^2\gamma}{\sigma}.
\]
Apply \citet[Lemma~2.1, Eq.~(2.6)]{ouimet2021PoissonLLT} with $\lambda = \sigma^2\gamma$. The standardized argument in that result is $w_n/\sqrt{\gamma}$. When $|w_n| \leq \sigma^{1/3}$, its absolute value is at most $\smash[t]{\gamma_0^{-2/3}\lambda^{1/6}}$. Thus, uniformly for $\gamma \in [\gamma_0,1 - \gamma_0]$ and $|w_n| \leq \sigma^{1/3}$,
\begin{equation}\label{eq:poisson.local}
\begin{aligned}
&\PP(N = n) \\
&~= \frac{1}{\sigma}\phi_{\gamma}(w_n) \left[1 + \frac{1}{\sigma}\ell_{1,\gamma}(w_n) + \frac{1}{\sigma^2}\left\{\ell_{2,\gamma}(w_n) + \frac{1}{2} \ell_{1,\gamma}(w_n)^2\right\} + \OO_{c_0}\left(\frac{1 + |w_n|^9}{\sigma^3}\right)\right],
\end{aligned}
\end{equation}
where
\[
\ell_{1,\gamma}(w) \leqdef \frac{w^3}{6\gamma^2} - \frac{w}{2\gamma}, \qquad
\ell_{2,\gamma}(w) \leqdef -\frac{w^4}{12\gamma^3} + \frac{w^2}{4\gamma^2} - \frac{1}{12\gamma}.
\]

\newpage
Since $K = N_1 - N_2$, with $N_1 \sim \Pois(\sigma^2\alpha)$ and $N_2 \sim \Pois(\sigma^2\beta)$ independent, we have
\begin{equation}\label{eq:diagonal.sum}
p_{\sigma^2,c}(k) = \sum_{j=\max(0,-k)}^{\infty} \PP(N_1 = j + k)\PP(N_2 = j), \qquad k \in \Z.
\end{equation}
Set $y_j \leqdef (j - \sigma^2\beta)/\sigma$. Then
\[
\frac{j + k - \sigma^2\alpha}{\sigma} = \delta_k + y_j, \qquad
\frac{j - \sigma^2\beta}{\sigma} = y_j.
\]
Let
\[
A_\sigma(\delta_k) \leqdef \left\{j \in \Z: |y_j| \leq \sigma^{1/3}, \ |\delta_k + y_j| \leq \sigma^{1/3}\right\}.
\]
If $j \notin A_\sigma(\delta_k)$, then either $|y_j| > \sigma^{1/3}$ or $|\delta_k + y_j| > \sigma^{1/3}$. In the first case, we bound $\PP(N_1 = j + k)$ uniformly by $C_{c_0}/\sigma$ using Stirling's formula at its mode, and the sum of $\PP(N_2 = j)$ is bounded by $\PP(|N_2 - \sigma^2\beta| > \sigma^{4/3})$. In the second case, we interchange the roles of $N_1$ and $N_2$. To bound both tail probabilities, take $\gamma \in \{\alpha,\beta\}$ and $N \sim \Pois(\sigma^2\gamma)$. The two-sided Chernoff bound and the expansion $(1 + u)\log(1 + u) - u = u^2/2 + \OO(|u|^3)$ at $u = \pm 1/(\gamma\sigma^{2/3})$ give
\[
\PP\big(|N - \sigma^2\gamma| > \sigma^{4/3}\big) \leq 2\exp\left\{-\frac{\sigma^{2/3}}{2\gamma} + \OO_{c_0}(1)\right\}.
\]
Since $\gamma \leq 1 - \gamma_0 < 1$ and $|\delta_k| \leq \sigma^{1/3}$, we have $\phi(\delta_k) \geq \phi(0)e^{-\sigma^{2/3}/2}$. It follows that the contribution of all $j \notin A_\sigma(\delta_k)$ to \eqref{eq:diagonal.sum} is $\OO_{c_0}(\sigma^{-1}\phi(\delta_k)\smash[t]{e^{-\kappa_{\mathrm{P}}\sigma^{2/3}}})$ for some $\kappa_{\mathrm{P}} = \kappa_{\mathrm{P}}(c_0) > 0$.

For $j \in A_\sigma(\delta_k)$, we have $j,j + k \in \N_0$ for all sufficiently large $\sigma$, so \eqref{eq:poisson.local} applies to both Poisson masses. After factoring out $\sigma^{-2}\phi_{\alpha}(\delta_k + y_j)\phi_{\beta}(y_j)$ and retaining terms through order $\sigma^{-2}$ in the product, the remainder is bounded by $C_{c_0}\sigma^{-3}(1 + |y_j| + |\delta_k + y_j|)^9$. This bound also covers the higher-order products because $(1 + |y_j| + |\delta_k + y_j|)^3/\sigma$ is bounded on $A_\sigma(\delta_k)$.

To sum the remainder, set $t_j \leqdef y_j + \beta\delta_k$. Completing the square gives
\[
\phi_{\alpha}(\delta_k + y_j)\phi_{\beta}(y_j) = \phi(\delta_k)\phi_{\alpha\beta}(t_j).
\]
Since $y_j = t_j - \beta\delta_k$ and $\delta_k + y_j = t_j + \alpha\delta_k$, the polynomial in the remainder is bounded by $C(1 + |\delta_k|^9)(1 + |t_j|^9)$. The sum $\sigma^{-1}\sum_{\smash[b]{j\in\Z}}(1 + |t_j|^9)\phi_{\alpha\beta}(t_j)$ is uniformly bounded: each unit interval contains at most $\sigma + 1$ points $t_j$, and the suprema of $(1 + |t|^9)\phi_{\alpha\beta}(t)$ over the intervals $[m_{\mathrm{bin}},m_{\mathrm{bin}} + 1]$, $m_{\mathrm{bin}} \in \Z$, are summable uniformly for $\gamma_0(1 - \gamma_0) \leq \alpha\beta \leq 1/4$.

It remains to extend the Gaussian-polynomial sums to all $j \in \Z$. For $j \notin A_\sigma(\delta_k)$, the same identities give $|t_j| > \sigma^{1/3} - \max(\alpha,\beta)|\delta_k| \geq \gamma_0\sigma^{1/3}$. Keeping half of the Gaussian exponent for summation and using the other half for exponential decay in $\sigma^{2/3}$ shows that the added terms contribute $\OO_{c_0}(\sigma^{-1}\phi(\delta_k)e^{-\kappa_{\mathrm{G}}\sigma^{2/3}})$ for some $\kappa_{\mathrm{G}} = \kappa_{\mathrm{G}}(c_0) > 0$. Consequently,
\begin{equation}\label{eq:diagonal.expansion}
\begin{aligned}
p_{\sigma^2,c}(k)
&= \sum_{j\in\Z}\frac{1}{\sigma^2}\phi_{\alpha}(\delta_k + y_j)\phi_{\beta}(y_j) \left[1 + \frac{1}{\sigma}L_1(\delta_k,y_j) + \frac{1}{\sigma^2}L_2(\delta_k,y_j)\right] \\
&\qquad + \OO_{c_0}\left(\frac{(1 + |\delta_k|^9)\phi(\delta_k)}{\sigma^4}\right),
\end{aligned}
\end{equation}
where, for $\delta,y \in \R$,
\[
L_1(\delta,y) \leqdef \ell_{1,\alpha}(\delta + y) + \ell_{1,\beta}(y),
\]
and
\[
L_2(\delta,y) \leqdef \ell_{2,\alpha}(\delta + y) + \ell_{2,\beta}(y) + \frac{1}{2} \{\ell_{1,\alpha}(\delta + y) + \ell_{1,\beta}(y)\}^2.
\]
The functions of $y$ appearing in \eqref{eq:diagonal.expansion} are Gaussian densities multiplied by polynomials. We shall use the following uniform Riemann-sum approximation. Let $L_0(\delta,y) \leqdef 1$, and, for $q \in \{0, 1, 2\}$, set
\[
f_{q,\delta,c}(y) \leqdef \phi_{\alpha}(\delta + y)\phi_{\beta}(y)L_q(\delta,y).
\]
The Euler-Maclaurin summation formula with remainder \citep[Theorem~B.5 and Eq.~(B.22), pp.~500 and 501]{montgomeryVaughan2007} gives, for every fixed $m \in \N$,
\begin{equation}\label{eq:riemann.schwartz}
\frac{1}{\sigma}\sum_{j\in\Z}f_{q,\delta,c}(y_j) = \int_{-\infty}^{\infty}f_{q,\delta,c}(y) \, \rd y + \OO_{c_0,m,q}\left((1 + |\delta|)^{3q}\phi(\delta)\sigma^{-2m}\right),
\end{equation}
uniformly for $|c| \leq c_0$ and $|\delta| \leq \sigma^{1/3}$. Indeed, let $g_{\sigma^2}(u) \leqdef \sigma^{-1}f_{q,\delta,c}(\sigma^{-1}(u - \sigma^2\beta))$. Apply the formula with order $2m$ to $g_{\sigma^2}$ on finite intervals. The boundary terms vanish as the endpoints tend to $\pm\infty$. The remainder is bounded by a constant depending only on $m$ times
\[
\int_{-\infty}^{\infty}|g_{\sigma^2}^{(2m)}(u)| \, \rd u = \sigma^{-2m}\int_{-\infty}^{\infty}|f_{q,\delta,c}^{(2m)}(y)| \, \rd y.
\]
With $t = y + \beta\delta$, the Gaussian product in $f_{q,\delta,c}$ is $\phi(\delta)\phi_{\alpha\beta}(t)$, and $L_q(\delta,t - \beta\delta)$ is a polynomial of total degree at most $3q$ whose coefficients are bounded uniformly for $|c| \leq c_0$. Differentiation with respect to $y$ acts only on $t$ and leaves the degree in $\delta$ at most $3q$. Integrating the resulting Gaussian times a polynomial and using the bounds on $\alpha\beta$ gives
\[
\int_{-\infty}^{\infty}|f_{q,\delta,c}^{(2m)}(y)| \, \rd y \leq C_{c_0,m,q}(1 + |\delta|)^{3q}\phi(\delta).
\]
Taking $m = 2$ in \eqref{eq:riemann.schwartz} suffices for \eqref{eq:p.integral.expansion} below, since the term with $L_q$ has prefactor $\sigma^{-(q + 1)}$ in the normalized lattice sum and $3q \leq 6$.

Next, from \eqref{eq:diagonal.expansion} and \eqref{eq:riemann.schwartz},
\begin{equation}\label{eq:p.integral.expansion}
\begin{aligned}
p_{\sigma^2,c}(k)
&= \frac{1}{\sigma}\int_{-\infty}^{\infty}\phi_{\alpha}(\delta_k + y)\phi_{\beta}(y) \, \rd y + \frac{1}{\sigma^2}\int_{-\infty}^{\infty}\phi_{\alpha}(\delta_k + y)\phi_{\beta}(y)L_1(\delta_k,y) \, \rd y \\
&\qquad + \frac{1}{\sigma^3}\int_{-\infty}^{\infty}\phi_{\alpha}(\delta_k + y)\phi_{\beta}(y)L_2(\delta_k,y) \, \rd y + \OO_{c_0}\left(\frac{(1 + |\delta_k|^9)\phi(\delta_k)}{\sigma^4}\right).
\end{aligned}
\end{equation}
The leading integral is
\begin{equation}\label{eq:leading.gaussian.integral}
\int_{-\infty}^{\infty}\phi_{\alpha}(\delta_k + y)\phi_{\beta}(y) \, \rd y = \phi(\delta_k),
\end{equation}
since $\alpha + \beta = 1$. For the correction terms, the same square completion gives the normalized density $\phi_{\alpha\beta}(y + \beta\delta_k)$, which is the density of
\[
G_{2,\delta_k} \sim \mathrm{Normal}(-\beta\delta_k, \alpha\beta).
\]
Consequently, for every bivariate polynomial $T$,
\[
\frac{1}{\phi(\delta_k)}\int_{-\infty}^{\infty}\phi_{\alpha}(\delta_k + y)\phi_{\beta}(y)T(\delta_k,y) \, \rd y = \EE[T(\delta_k,G_{2,\delta_k})].
\]
Define
\[
G_{1,\delta_k} \leqdef \delta_k + G_{2,\delta_k} \sim \mathrm{Normal}(\alpha\delta_k, \alpha\beta).
\]
Then $G_{1,\delta_k} = \alpha\delta_k + \sqrt{\alpha\beta}Z$ and $G_{2,\delta_k} = -\beta\delta_k + \sqrt{\alpha\beta}Z$ for a standard normal random variable $Z$. Since $\alpha + \beta = 1$ and $\alpha - \beta = c$, the first correction in \eqref{eq:p.integral.expansion} is obtained from
\[
\begin{gathered}
\EE[G_{1,\delta_k}] = \alpha\delta_k, \qquad \EE[G_{1,\delta_k}^3] = \alpha^3\delta_k^3 + 3\alpha^2\beta\delta_k, \\
\EE[G_{2,\delta_k}] = -\beta\delta_k, \qquad \EE[G_{2,\delta_k}^3] = -\beta^3\delta_k^3 - 3\alpha\beta^2\delta_k.
\end{gathered}
\]
Indeed,
\[
\begin{gathered}
\EE[\ell_{1,\alpha}(G_{1,\delta_k})] = \frac{\EE[G_{1,\delta_k}^3]}{6\alpha^2} - \frac{\EE[G_{1,\delta_k}]}{2\alpha} = \frac{\alpha}{6}H_3(\delta_k), \\
\EE[\ell_{1,\beta}(G_{2,\delta_k})] = \frac{\EE[G_{2,\delta_k}^3]}{6\beta^2} - \frac{\EE[G_{2,\delta_k}]}{2\beta} = -\frac{\beta}{6}H_3(\delta_k).
\end{gathered}
\]
Thus
\begin{equation}\label{eq:first.gaussian.identity}
\frac{1}{\phi(\delta_k)}\int_{-\infty}^{\infty}\phi_{\alpha}(\delta_k + y)\phi_{\beta}(y)L_1(\delta_k,y) \, \rd y = \frac{c}{6}H_3(\delta_k).
\end{equation}

For the second correction in \eqref{eq:p.integral.expansion}, using
\[
\begin{gathered}
\EE[G_{1,\delta_k}^2] = \alpha^2\delta_k^2 + \alpha\beta, \qquad \EE[G_{1,\delta_k}^4] = \alpha^4\delta_k^4 + 6\alpha^3\beta\delta_k^2 + 3\alpha^2\beta^2, \\
\EE[G_{2,\delta_k}^2] = \beta^2\delta_k^2 + \alpha\beta, \qquad \EE[G_{2,\delta_k}^4] = \beta^4\delta_k^4 + 6\alpha\beta^3\delta_k^2 + 3\alpha^2\beta^2,
\end{gathered}
\]
we get
\[
\begin{gathered}
\EE[\ell_{2,\alpha}(G_{1,\delta_k})] = -\frac{\alpha\delta_k^4}{12} + \left(\frac{1}{4} - \frac{\beta}{2}\right)\delta_k^2 + \frac{\beta}{4} - \frac{1}{12\alpha}, \\
\EE[\ell_{2,\beta}(G_{2,\delta_k})] = -\frac{\beta\delta_k^4}{12} + \left(\frac{1}{4} - \frac{\alpha}{2}\right)\delta_k^2 + \frac{\alpha}{4} - \frac{1}{12\beta}.
\end{gathered}
\]
Therefore
\[
\EE[\ell_{2,\alpha}(G_{1,\delta_k}) + \ell_{2,\beta}(G_{2,\delta_k})] = -\frac{\delta_k^4}{12} + \frac{1}{4} - \frac{1}{12\alpha\beta}.
\]
It remains to compute the square term in $L_2$. Since
\[
L_1(\delta_k,G_{2,\delta_k}) = \frac{c\delta_k^3}{6} + \frac{2\alpha\beta\delta_k^2 - 1}{2\sqrt{\alpha\beta}}Z - \frac{c\delta_k}{2}Z^2 + \frac{1 + c^2}{12\sqrt{\alpha\beta}}Z^3,
\]
the identities $\EE[Z^2] = 1$, $\EE[Z^4] = 3$, $\EE[Z^6] = 15$, and the vanishing of the odd moments give
\[
\begin{aligned}
\EE[L_1(\delta_k,G_{2,\delta_k})^2]
&= \left(\frac{c\delta_k^3}{6}\right)^2 + \left(\frac{2\alpha\beta\delta_k^2 - 1}{2\sqrt{\alpha\beta}}\right)^2 + 3\left(\frac{c\delta_k}{2}\right)^2 + 15\left(\frac{1 + c^2}{12\sqrt{\alpha\beta}}\right)^2 \\
&\qquad + 2\left(\frac{c\delta_k^3}{6}\right)\left(-\frac{c\delta_k}{2}\right) + 6\left(\frac{2\alpha\beta\delta_k^2 - 1}{2\sqrt{\alpha\beta}}\right)\left(\frac{1 + c^2}{12\sqrt{\alpha\beta}}\right) \\
&= \frac{c^2}{36}H_6(\delta_k) + \frac{\delta_k^4}{4} - \frac{\delta_k^2}{2} - \frac{1}{4} + \frac{1}{6\alpha\beta}.
\end{aligned}
\]
Combining the expectations of $\ell_{2,\alpha}(G_{1,\delta_k}) + \ell_{2,\beta}(G_{2,\delta_k})$ and $L_1(\delta_k,G_{2,\delta_k})^2$ yields
\[
\begin{aligned}
\EE[L_2(\delta_k,G_{2,\delta_k})]
&= \EE[\ell_{2,\alpha}(G_{1,\delta_k}) + \ell_{2,\beta}(G_{2,\delta_k})] + \frac{1}{2} \EE[L_1(\delta_k,G_{2,\delta_k})^2] \\
&= \left(-\frac{\delta_k^4}{12} + \frac{1}{4} - \frac{1}{12\alpha\beta}\right) + \frac{1}{2}\left\{\frac{c^2}{36}H_6(\delta_k) + \frac{\delta_k^4}{4} - \frac{\delta_k^2}{2} - \frac{1}{4} + \frac{1}{6\alpha\beta}\right\} \\
&= \frac{\delta_k^4 - 6\delta_k^2 + 3}{24} + \frac{c^2}{72}H_6(\delta_k) \\
&= \frac{1}{24}H_4(\delta_k) + \frac{c^2}{72}H_6(\delta_k).
\end{aligned}
\]
Hence
\begin{equation}\label{eq:second.gaussian.identity}
\frac{1}{\phi(\delta_k)}\int_{-\infty}^{\infty}\phi_{\alpha}(\delta_k + y)\phi_{\beta}(y)L_2(\delta_k,y) \, \rd y = \frac{1}{24}H_4(\delta_k) + \frac{c^2}{72}H_6(\delta_k).
\end{equation}

Combining \eqref{eq:p.integral.expansion}, \eqref{eq:leading.gaussian.integral}, \eqref{eq:first.gaussian.identity} and \eqref{eq:second.gaussian.identity} proves \eqref{eq:LLT.ratio}. It remains to prove \eqref{eq:LLT.log.ratio}. Fix $M < \infty$. Uniformly for $|\delta_k| \leq M$ and $|c| \leq c_0$, \eqref{eq:LLT.ratio} gives
\[
\frac{p_{\sigma^2,c}(k)}{\sigma^{-1}\phi(\delta_k)} = 1 + u_{\sigma,k}, \qquad u_{\sigma,k} = \frac{c}{6\sigma}H_3(\delta_k) + \frac{1}{\sigma^2}\left\{\frac{1}{24}H_4(\delta_k) + \frac{c^2}{72}H_6(\delta_k)\right\} + \OO_{M,c_0}(\sigma^{-3}).
\]
Since $u_{\sigma,k} = \OO_{M,c_0}(\sigma^{-1})$, the Taylor expansion $\log(1 + u) = u - u^2/2 + \OO(u^3)$ yields
\[
\begin{aligned}
\log\left(\frac{p_{\sigma^2,c}(k)}{\sigma^{-1}\phi(\delta_k)}\right)
&= \frac{c}{6\sigma}H_3(\delta_k) + \frac{1}{\sigma^2}\left[\frac{1}{24}H_4(\delta_k) + \frac{c^2}{72}H_6(\delta_k) - \frac{1}{2}\left\{\frac{c}{6}H_3(\delta_k)\right\}^2\right] \\
&\qquad+ \OO_{M,c_0}(\sigma^{-3}).
\end{aligned}
\]
The identity
\[
\frac{1}{24}H_4(\delta_k) + \frac{c^2}{72}H_6(\delta_k) - \frac{1}{2}\left\{\frac{c}{6}H_3(\delta_k)\right\}^2 = \frac{1 - 3c^2}{24}\delta_k^4 + \frac{-1 + 2c^2}{4}\delta_k^2 + \frac{3 - 5c^2}{24}
\]
proves \eqref{eq:LLT.log.ratio}, and the theorem follows.
\end{proof}

\begin{remark}\label{rem:special.cases}
When $c = 0$, the Skellam distribution is symmetric and the first-order term in \eqref{eq:LLT.ratio} vanishes. At $k = 0$, \eqref{eq:LLT.ratio} gives
\[
p_{\sigma^2,0}(0) = \frac{1}{\sqrt{2\pi}\sigma}\left(1 + \frac{1}{8\sigma^2} + \OO(\sigma^{-3})\right).
\]
The large-argument expansion of $I_{\nu}$ \citep[Eq.~10.40.1]{olver2010NIST}, with $\nu = 0$ and $z = \sigma^2$, gives
\[
e^{-\sigma^2}I_0(\sigma^2) = \frac{1}{\sqrt{2\pi}\sigma}\left(1 + \frac{1}{8\sigma^2} + \frac{9}{128\sigma^4} + \frac{225}{3072\sigma^6} + \OO(\sigma^{-8})\right),
\]
which gives the sharper relative remainder of order $\sigma^{-4}$ after the first correction. Formally setting $c = 1$ in \eqref{eq:LLT.ratio}, the coefficients recover the familiar local expansion for the Poisson pmf; this is consistent with the boundary case $\lambda_2 = 0$, although the uniform proof above is stated only for $c$ bounded away from $\pm1$.
\end{remark}

\section{Cdf expansion and continuity correction}\label{sec:cdf}

Summing the local expansion for the Skellam pmf gives an Edgeworth-type expansion for the cdf with absolute error $\OO_{c_0}(\sigma^{-3})$, uniformly over all integer thresholds and $|c| \leq c_0 < 1$. When $c$ is fixed and $\sigma^2 = n\in \N$, $K$ has the same law as a sum of $\sigma^2$ independent $\Sk(\alpha,\beta)$ random variables. In this case, the lower-tail expansion in \eqref{eq:cdf.lower.expansion} agrees through order $\sigma^{-2}$ with the continuity-corrected Edgeworth expansion of \citet[p.~982, Eq.~(2)]{kolassa1990edgeworth}. Their variance adjustment gives the same lower-tail lattice term $\delta_{a + 1/2}\phi(\delta_{a + 1/2})/(24n)$ that follows from the midpoint formula \eqref{eq:midpoint.tail} by complementation.

\begin{theorem}[Cdf expansion]\label{thm:cdf.expansion}
Fix $c_0 \in (0,1)$, and let $K \sim \Sk(\lambda_1,\lambda_2)$ under the parameterization \eqref{eq:param.sc}. As $\sigma^2 \to \infty$, the following expansions hold uniformly for $|c| \leq c_0$ and all $a \in \Z$. For the lower tail,
\begin{equation}\label{eq:cdf.lower.expansion}
\begin{aligned}
\PP(K \leq a)
&= \Phi(\delta_{a + 1/2}) - \frac{c}{6\sigma}\big(\delta_{a + 1/2}^2 - 1\big)\phi(\delta_{a + 1/2}) \\
&\qquad + \frac{\phi(\delta_{a + 1/2})}{\sigma^2}\left\{\frac{-\delta_{a + 1/2}^3 + 4\delta_{a + 1/2}}{24} - \frac{c^2}{72}\big(\delta_{a + 1/2}^5 - 10\delta_{a + 1/2}^3 + 15\delta_{a + 1/2}\big)\right\} \\
&\qquad + \OO_{c_0}(\sigma^{-3}).
\end{aligned}
\end{equation}
For the upper tail,
\begin{equation}\label{eq:cdf.upper.expansion}
\begin{aligned}
\PP(K \geq a)
&= \Psi(\delta_{a - 1/2}) + \frac{c}{6\sigma}\big(\delta_{a - 1/2}^2 - 1\big)\phi(\delta_{a - 1/2}) \\
&\qquad + \frac{\phi(\delta_{a - 1/2})}{\sigma^2}\left\{\frac{\delta_{a - 1/2}^3 - 4\delta_{a - 1/2}}{24} + \frac{c^2}{72}\big(\delta_{a - 1/2}^5 - 10\delta_{a - 1/2}^3 + 15\delta_{a - 1/2}\big)\right\} \\
&\qquad + \OO_{c_0}(\sigma^{-3}).
\end{aligned}
\end{equation}
\end{theorem}

\begin{proof}[Proof of Theorem~\ref{thm:cdf.expansion}]
It suffices to prove \eqref{eq:cdf.upper.expansion}, since $\PP(K \leq a) = 1 - \PP(K \geq a + 1)$. The centered log moment generating function satisfies
\[
\log \EE[e^{\xi(K - \mu)}] = \sigma^2\{\cosh(\xi) - 1 + c(\sinh(\xi) - \xi)\} \leq C\sigma^2 \xi^2, \qquad |\xi| \leq 1,
\]
for an absolute constant $C > 0$. Applying the exponential Markov bound to the two tails with $\xi = \pm \sigma^{-2/3}/(2C)$ gives, for all sufficiently large $\sigma$,
\[
\PP(|K - \mu| > \sigma^{4/3}) \leq 2\exp\{-\sigma^{2/3}/(4C)\}.
\]
We may therefore apply Theorem~\ref{thm:LLT.skellam} on $|\delta_k| \leq \sigma^{1/3}$ to obtain
\begin{equation}\label{eq:tail.sum.start}
\begin{aligned}
\PP(K \geq a)
&= \sum_{k=a}^{\infty}\sigma^{-1}\phi(\delta_k) + \frac{1}{\sigma}\sum_{k=a}^{\infty}\sigma^{-1}\phi(\delta_k)P_{1,c}(\delta_k) + \frac{1}{\sigma^2}\sum_{k=a}^{\infty}\sigma^{-1}\phi(\delta_k)P_{2,c}(\delta_k) + \OO_{c_0}(\sigma^{-3}),
\end{aligned}
\end{equation}
where
\[
P_{1,c}(y) \leqdef \frac{c}{6}H_3(y), \qquad
P_{2,c}(y) \leqdef \frac{1}{24}H_4(y) + \frac{c^2}{72}H_6(y).
\]
Indeed, the absolute contribution of the Gaussian-polynomial terms outside $|\delta_k| \leq \sigma^{1/3}$ is exponentially small, uniformly over the shifted lattice and $|c| \leq c_0$. For any starting point $a$, the sum of the absolute local errors is at most
\[
\frac{C_{c_0}}{\sigma^3}\sum_{k\in\Z}\sigma^{-1}(1 + |\delta_k|^9)\phi(\delta_k) = \OO_{c_0}(\sigma^{-3}).
\]
Both estimates follow by bounding $(1 + |y|^9)\phi(y)$ by a constant times $e^{-y^2/4}$ and comparing the Gaussian sums on each side of the origin with their integrals.

The points $\delta_k$ are the midpoints of the intervals $[\delta_{k - 1/2},\delta_{k + 1/2}]$, whose common length is $\sigma^{-1}$. If $f$ is one of the functions $\phi$, $P_{1,c}\phi$, $P_{2,c}\phi$, or a derivative of one of these functions, then $f$ is a Gaussian density times a polynomial whose coefficients are bounded uniformly for $|c| \leq c_0$. Taylor's formula around the midpoint $\delta_k$ gives
\[
\begin{aligned}
\int_{\delta_{k - 1/2}}^{\delta_{k + 1/2}} f(y) \, \rd y
&= \int_{-1/(2\sigma)}^{1/(2\sigma)} \left\{f(\delta_k) + uf'(\delta_k) + \frac{u^2}{2}f''(\delta_k) + \frac{u^3}{6}f'''(\delta_k)\right\} \, \rd u + R_{k,\sigma^2} \\
&= \sigma^{-1}f(\delta_k) + \frac{1}{24\sigma^3}f''(\delta_k) + R_{k,\sigma^2},
\end{aligned}
\]
where the integral form of the Taylor remainder gives
\[
|R_{k,\sigma^2}| \leq C\sigma^{-4}\int_{\delta_{k - 1/2}}^{\delta_{k + 1/2}}|f^{(4)}(y)| \, \rd y.
\]
The integral of $|f^{(4)}|$ over $\R$ is bounded uniformly for $|c| \leq c_0$. Consequently, $\sum_{k=a}^{\infty}|R_{k,\sigma^2}| = \OO_{c_0}(\sigma^{-4})$ uniformly over all $a \in \Z$. Summing over $k \geq a$ yields
\[
\int_{\delta_{a - 1/2}}^{\infty} f(y) \, \rd y = \sum_{k=a}^{\infty}\sigma^{-1}f(\delta_k) + \frac{1}{24\sigma^2}\sum_{k=a}^{\infty}\sigma^{-1}f''(\delta_k) + \OO_{c_0}(\sigma^{-4}).
\]
Applying the same midpoint argument to $f''$, this time expanding to first order with an integrated remainder bounded by $C\sigma^{-2}\int_{\R}|f^{(4)}(y)| \, \rd y$, gives
\[
\sum_{k=a}^{\infty}\sigma^{-1}f''(\delta_k) = \int_{\delta_{a - 1/2}}^{\infty} f''(y) \, \rd y + \OO_{c_0}(\sigma^{-2}) = -f'(\delta_{a - 1/2}) + \OO_{c_0}(\sigma^{-2}).
\]
Therefore
\begin{equation}\label{eq:midpoint.tail.general}
\sum_{k=a}^{\infty}\sigma^{-1}f(\delta_k) = \int_{\delta_{a - 1/2}}^{\infty} f(y) \, \rd y + \frac{f'(\delta_{a - 1/2})}{24\sigma^2} + \OO_{c_0}(\sigma^{-4}).
\end{equation}
Taking $f = \phi$ in \eqref{eq:midpoint.tail.general}, we get
\begin{equation}\label{eq:midpoint.tail}
\begin{aligned}
\sum_{k=a}^{\infty}\sigma^{-1}\phi(\delta_k)
&= \int_{\delta_{a - 1/2}}^{\infty} \phi(y) \, \rd y + \frac{\phi'(\delta_{a - 1/2})}{24\sigma^2} + \OO(\sigma^{-4}) \\
&= \Psi(\delta_{a - 1/2}) - \frac{\delta_{a - 1/2}\phi(\delta_{a - 1/2})}{24\sigma^2} + \OO(\sigma^{-4}),
\end{aligned}
\end{equation}
because $\phi'(\delta_{a - 1/2}) = -\delta_{a - 1/2}\phi(\delta_{a - 1/2})$.

\newpage
For the first correction term in \eqref{eq:tail.sum.start}, applying \eqref{eq:midpoint.tail.general} with $f = P_{1,c}\phi$ gives
\[
\frac{1}{\sigma}\sum_{k=a}^{\infty}\sigma^{-1}\phi(\delta_k)P_{1,c}(\delta_k) = \frac{1}{\sigma}\int_{\delta_{a - 1/2}}^{\infty} P_{1,c}(y)\phi(y) \, \rd y + \frac{(P_{1,c}\phi)'(\delta_{a - 1/2})}{24\sigma^3} + \OO_{c_0}(\sigma^{-5}).
\]
Hence
\begin{equation}\label{eq:first.cdf.correction}
\frac{1}{\sigma}\sum_{k=a}^{\infty}\sigma^{-1}\phi(\delta_k)P_{1,c}(\delta_k) = \frac{1}{\sigma}\int_{\delta_{a - 1/2}}^{\infty} P_{1,c}(y)\phi(y) \, \rd y + \OO_{c_0}(\sigma^{-3}).
\end{equation}
Similarly, applying \eqref{eq:midpoint.tail.general} with $f = P_{2,c}\phi$ gives
\begin{equation}\label{eq:second.cdf.correction}
\frac{1}{\sigma^2}\sum_{k=a}^{\infty}\sigma^{-1}\phi(\delta_k)P_{2,c}(\delta_k) = \frac{1}{\sigma^2}\int_{\delta_{a - 1/2}}^{\infty} P_{2,c}(y)\phi(y) \, \rd y + \OO_{c_0}(\sigma^{-4}).
\end{equation}

By the definition of the Hermite polynomials,
\[
\frac{\rd}{\rd y}\{H_j(y)\phi(y)\} = -H_{j + 1}(y)\phi(y), \qquad j \in \N_0,
\]
as also recorded by \citet[Eq.~18.9.28]{olver2010NIST}. Integrating this identity and using $H_j(y)\phi(y) \to 0$ as $y \to \infty$ gives
\begin{equation}\label{eq:Hermite.tail.identities}
\begin{aligned}
\int_{\delta_{a - 1/2}}^{\infty} H_3(y)\phi(y) \, \rd y
&= H_2(\delta_{a - 1/2})\phi(\delta_{a - 1/2}) = (\delta_{a - 1/2}^2 - 1)\phi(\delta_{a - 1/2}),\\
\int_{\delta_{a - 1/2}}^{\infty} H_4(y)\phi(y) \, \rd y
&= H_3(\delta_{a - 1/2})\phi(\delta_{a - 1/2}) = (\delta_{a - 1/2}^3 - 3\delta_{a - 1/2})\phi(\delta_{a - 1/2}),\\
\int_{\delta_{a - 1/2}}^{\infty} H_6(y)\phi(y) \, \rd y
&= H_5(\delta_{a - 1/2})\phi(\delta_{a - 1/2}) = (\delta_{a - 1/2}^5 - 10\delta_{a - 1/2}^3 + 15\delta_{a - 1/2})\phi(\delta_{a - 1/2}).
\end{aligned}
\end{equation}
Therefore
\[
\int_{\delta_{a - 1/2}}^{\infty} P_{1,c}(y)\phi(y) \, \rd y = \frac{c}{6}(\delta_{a - 1/2}^2 - 1)\phi(\delta_{a - 1/2}),
\]
and
\[
\int_{\delta_{a - 1/2}}^{\infty} P_{2,c}(y)\phi(y) \, \rd y = \left\{\frac{\delta_{a - 1/2}^3 - 3\delta_{a - 1/2}}{24} + \frac{c^2}{72}(\delta_{a - 1/2}^5 - 10\delta_{a - 1/2}^3 + 15\delta_{a - 1/2})\right\}\phi(\delta_{a - 1/2}).
\]
Combining \eqref{eq:tail.sum.start}, \eqref{eq:midpoint.tail}, \eqref{eq:first.cdf.correction}, \eqref{eq:second.cdf.correction} and \eqref{eq:Hermite.tail.identities}, we obtain
\[
\begin{aligned}
\PP(K \geq a)
&= \Psi(\delta_{a - 1/2}) - \frac{\delta_{a - 1/2}\phi(\delta_{a - 1/2})}{24\sigma^2} + \frac{c}{6\sigma}(\delta_{a - 1/2}^2 - 1)\phi(\delta_{a - 1/2}) \\
&\quad + \frac{\phi(\delta_{a - 1/2})}{\sigma^2}\left\{\frac{\delta_{a - 1/2}^3 - 3\delta_{a - 1/2}}{24} + \frac{c^2}{72}(\delta_{a - 1/2}^5 - 10\delta_{a - 1/2}^3 + 15\delta_{a - 1/2})\right\} + \OO_{c_0}(\sigma^{-3}) \\
&= \Psi(\delta_{a - 1/2}) + \frac{c}{6\sigma}(\delta_{a - 1/2}^2 - 1)\phi(\delta_{a - 1/2}) \\
&\quad + \frac{\phi(\delta_{a - 1/2})}{\sigma^2}\left\{\frac{\delta_{a - 1/2}^3 - 4\delta_{a - 1/2}}{24} + \frac{c^2}{72}(\delta_{a - 1/2}^5 - 10\delta_{a - 1/2}^3 + 15\delta_{a - 1/2})\right\} + \OO_{c_0}(\sigma^{-3}).
\end{aligned}
\]
This proves \eqref{eq:cdf.upper.expansion}.
\end{proof}

For bounded standardized thresholds, the following corollary absorbs the correction terms of orders $\sigma^{-1}$ and $\sigma^{-2}$ in Theorem~\ref{thm:cdf.expansion} into a shift of the threshold. Evaluating the normal cdf at this shifted threshold gives an approximation with absolute error of order $\sigma^{-3}$.

\begin{corollary}[Refined continuity correction]\label{cor:refined.continuity.correction}
Fix $c_0 \in (0,1)$ and $M < \infty$. Suppressing the dependence on $c$, define for $a \in \Z$
\begin{equation}\label{eq:chi.star.def}
\chi_{\sigma^2}^{\star} (a) \leqdef \frac{1}{2} + \frac{c}{6}\big(\delta_{a - 1/2}^2 - 1\big) + \frac{1}{\sigma}\left\{\frac{\delta_{a - 1/2}^3 - 4\delta_{a - 1/2}}{24} + \frac{c^2}{36}\big(-4\delta_{a - 1/2}^3 + 7\delta_{a - 1/2}\big)\right\}.
\end{equation}
Then, as $\sigma^2 \to \infty$, uniformly for $|c| \leq c_0$ and for all $a \in \Z$ with $|\delta_{a - 1/2}| \leq M$,
\begin{equation}\label{eq:cc.tail}
\PP(K \geq a) = \Psi\big(\delta_{a - \chi_{\sigma^2}^{\star} (a)}\big) + \OO_{M,c_0}(\sigma^{-3}).
\end{equation}
Equivalently, uniformly for $|c| \leq c_0$ and $|\delta_{a + 1/2}| \leq M$,
\begin{equation}\label{eq:cc.cdf}
\PP(K \leq a) = \Phi\big(\delta_{a + 1 - \chi_{\sigma^2}^{\star} (a + 1)}\big) + \OO_{M,c_0}(\sigma^{-3}).
\end{equation}
\end{corollary}

\begin{proof}[Proof of Corollary~\ref{cor:refined.continuity.correction}]
It suffices to prove \eqref{eq:cc.tail}, since \eqref{eq:cc.cdf} follows by complementation. For simplicity, let $x \leqdef \delta_{a - 1/2}$ and write
\[
\chi_{\sigma^2}^{\star} (a) = \frac{1}{2} + d_0(x) + \frac{1}{\sigma}d_1(x),
\]
where
\[
d_0(x) \leqdef \frac{c}{6}(x^2 - 1), \qquad
d_1(x) \leqdef \frac{x^3 - 4x}{24} + \frac{c^2}{36}(-4x^3 + 7x).
\]
Since
\[
\delta_{a - \chi_{\sigma^2}^{\star} (a)} = x - \frac{d_0(x)}{\sigma} - \frac{d_1(x)}{\sigma^2},
\]
the Taylor expansion
\[
\Psi\left(x - \frac{d_0(x)}{\sigma} - \frac{d_1(x)}{\sigma^2}\right) = \Psi(x) - \left(\frac{d_0(x)}{\sigma} + \frac{d_1(x)}{\sigma^2}\right)\Psi'(x) + \frac{d_0(x)^2}{2\sigma^2}\Psi''(x) + \OO_{M,c_0}(\sigma^{-3}),
\]
together with
\[
\Psi'(x) = -\phi(x), \qquad \Psi''(x) = x\phi(x),
\]
yields
\begin{equation}\label{eq:Psi.shift.expansion}
\Psi\big(\delta_{a - \chi_{\sigma^2}^{\star} (a)}\big) = \Psi(x) + \frac{d_0(x)}{\sigma}\phi(x) + \frac{1}{\sigma^2}\left\{d_1(x)\phi(x) + \frac{1}{2} d_0(x)^2x\phi(x)\right\} + \OO_{M,c_0}(\sigma^{-3}).
\end{equation}
The order $\sigma^{-1}$ term in \eqref{eq:Psi.shift.expansion} is
\[
\frac{c}{6\sigma}(x^2 - 1)\phi(x),
\]
which matches \eqref{eq:cdf.upper.expansion}. For the order $\sigma^{-2}$ term, the definition of $d_1$ gives
\[
\begin{aligned}
d_1(x) + \frac{1}{2} d_0(x)^2x
&= \frac{x^3 - 4x}{24} + \frac{c^2}{36}(-4x^3 + 7x) + \frac{c^2}{72}x(x^2 - 1)^2\\
&= \frac{x^3 - 4x}{24} + \frac{c^2}{72}(x^5 - 10x^3 + 15x),
\end{aligned}
\]
which is the polynomial multiplying $\phi(x)/\sigma^2$ in \eqref{eq:cdf.upper.expansion}. This proves \eqref{eq:cc.tail}.
\end{proof}

\section{Median of a jittered Skellam random variable}\label{sec:jittered.median}

The next result is the Skellam analogue of the jittered-median asymptotics for the Poisson distribution \citep[Theorem~1]{coeurjolly2020jittered} and for the negative binomial distribution \citep[Theorem~2]{ouimet2023refined}. As in those two results, uniform jittering removes the order-one lattice oscillations in the centered median.

\begin{theorem}[Median after uniform jittering]\label{thm:jittered.median}
Fix $c_0 \in (0,1)$. Let $K \sim \Sk(\lambda_1,\lambda_2)$ under \eqref{eq:param.sc}, and let $U \sim \Unif(0,1)$ be independent of $K$. The unique median $m_{\sigma^2}(c) \leqdef \Med(K + U)$ satisfies, as $\sigma^2 \to \infty$,
\begin{equation}\label{eq:median.asymptotic}
m_{\sigma^2}(c) - \mu = \frac{1}{2} - \frac{c}{6} + \OO_{c_0}(\sigma^{-2}), \qquad |c| \leq c_0.
\end{equation}
Equivalently,
\[
m_{\sigma^2}(c) = \lambda_1 - \lambda_2 + \frac{1}{2} - \frac{\lambda_1 - \lambda_2}{6(\lambda_1 + \lambda_2)} + \OO_{c_0}\big((\lambda_1 + \lambda_2)^{-1}\big).
\]
\end{theorem}

\begin{proof}[Proof of Theorem~\ref{thm:jittered.median}]
Let $X \leqdef K + U$. Since the density of $X$ is equal to $p_{\sigma^2,c}(k)$ on each interval $(k,k + 1)$, $k \in \Z$, and since $p_{\sigma^2,c}(k) > 0$ for all $k \in \Z$, the cdf of $X$ is continuous and strictly increasing. Therefore the median $m_{\sigma^2}(c)$ is unique.

We first show that the median is at bounded distance from $\mu$. For fixed $A \in \R$, write $k_{1/2,A} = \lceil \mu + A \rceil - 1$ and $\theta_{1/2,A} = \mu + A - k_{1/2,A} \in (0,1]$. Conditioning on $U$ gives
\[
\PP(X \leq \mu + A) = \theta_{1/2,A} \, \PP(K \leq k_{1/2,A}) + (1 - \theta_{1/2,A}) \, \PP(K \leq k_{1/2,A} - 1).
\]
For $k \in \{k_{1/2,A} - 1,k_{1/2,A}\}$, we have $\delta_{k + 1/2} = \OO_A(\sigma^{-1})$. Expanding \eqref{eq:cdf.lower.expansion} at zero therefore gives
\[
\PP(K \leq k) = \frac{1}{2} + \frac{\phi(0)}{\sigma}\left(k + \frac{1}{2} - \mu + \frac{c}{6}\right) + \OO_{A,c_0}(\sigma^{-3}).
\]
Since $k_{1/2,A} + \theta_{1/2,A} = \mu + A$, it follows that, uniformly for $|c| \leq c_0$,
\[
\PP(X \leq \mu + A) - \frac{1}{2} = \frac{\phi(0)}{\sigma}\left(A - \frac{1}{2} + \frac{c}{6}\right) + \OO_{A,c_0}(\sigma^{-3}).
\]
Taking $A = -1$ and $A = 1$ shows that $\mu - 1 < m_{\sigma^2}(c) < \mu + 1$ for all sufficiently large $\sigma^2$, uniformly for $|c| \leq c_0$. In particular,
\begin{equation}\label{eq:median.tight}
m_{\sigma^2}(c) - \mu = \OO_{c_0}(1).
\end{equation}

Write
\[
r \leqdef \lceil m_{\sigma^2}(c)\rceil - 1, \qquad
\theta \leqdef m_{\sigma^2}(c) - r \in (0,1].
\]
Conditioning on $U$ gives
\[
\PP(X \leq m_{\sigma^2}(c)) = \theta \, \PP(K \leq r) + (1 - \theta) \, \PP(K \leq r - 1).
\]
Since the left-hand side is $1/2$, Corollary~\ref{cor:refined.continuity.correction} gives
\begin{equation}\label{eq:median.cc.start}
\frac{1}{2} = \theta \, \Phi\big(\delta_{r + 1 - \chi_{\sigma^2}^{\star} (r + 1)}\big) + (1 - \theta) \, \Phi\big(\delta_{r - \chi_{\sigma^2}^{\star} (r)}\big) + \OO_{c_0}(\sigma^{-3}).
\end{equation}
The two arguments of $\Phi$ in \eqref{eq:median.cc.start} are $\OO_{c_0}(\sigma^{-1})$ by \eqref{eq:median.tight}. Hence
\[
\Phi(z) = \frac{1}{2} + \phi(0) \, z + \OO(z^3), \qquad z \to 0,
\]
and \eqref{eq:median.cc.start} becomes, after subtracting $1/2$ and multiplying by $\sigma/\phi(0)$,
\[
0 = \theta \, \{r + 1 - \chi_{\sigma^2}^{\star} (r + 1) - \mu\} + (1 - \theta) \, \{r - \chi_{\sigma^2}^{\star} (r) - \mu\} + \OO_{c_0}(\sigma^{-2}).
\]
Since $r + \theta = m_{\sigma^2}(c)$, this is
\begin{equation}\label{eq:median.weighted.chi}
m_{\sigma^2}(c) - \mu = \theta \, \chi_{\sigma^2}^{\star} (r + 1) + (1 - \theta) \, \chi_{\sigma^2}^{\star} (r) + \OO_{c_0}(\sigma^{-2}).
\end{equation}
By \eqref{eq:median.tight} and the definition of $r$, we have $r - \mu = \OO_{c_0}(1)$ and $r + 1 - \mu = \OO_{c_0}(1)$. Consequently, $\delta_{r - 1/2} = \OO_{c_0}(\sigma^{-1})$ and $\delta_{r + 1/2} = \OO_{c_0}(\sigma^{-1})$. Substituting these bounds into \eqref{eq:chi.star.def} gives
\begin{equation}\label{eq:chi.central}
\chi_{\sigma^2}^{\star} (r) = \frac{1}{2} - \frac{c}{6} + \OO_{c_0}(\sigma^{-2}), \qquad
\chi_{\sigma^2}^{\star} (r + 1) = \frac{1}{2} - \frac{c}{6} + \OO_{c_0}(\sigma^{-2}).
\end{equation}
Substituting \eqref{eq:chi.central} into \eqref{eq:median.weighted.chi} proves \eqref{eq:median.asymptotic}.
\end{proof}

\begin{remark}\label{rem:median.interpretation}
The constant $1/2 - c/6$ interpolates between known limiting regimes. When $c = 0$, $K$ is symmetric around zero and $U$ is symmetric around $1/2$. By independence, $K + U$ is symmetric around $1/2$, so its unique median is $m_{\sigma^2}(0) = 1/2$ for every $\sigma^2 > 0$. At the Poisson boundary $c = 1$, the formal value is $1/3$, which is the classical jittered-Poisson median constant of \citet[Theorem~1]{coeurjolly2020jittered}.
\end{remark}

\section{Robust estimation of \texorpdfstring{$\lambda_1 - \lambda_2$}{lambda\_1 - lambda\_2}}\label{sec:robust.estimation}

For $n \in \N$, let $K_1,\ldots,K_n$ be independent copies of $K \sim \Sk(\lambda_1,\lambda_2)$. The parameter of interest is
\[
\mu = \lambda_1 - \lambda_2.
\]
The sample mean estimates $\mu$ without bias, but it is sensitive to contamination. The median expansion in Theorem~\ref{thm:jittered.median} suggests a median-based robust estimator after adding independent uniform jitter.

Let $U_1,\ldots,U_n$ be independent $\Unif(0,1)$ random variables, independent of the sample, and define
\begin{equation}\label{eq:X.i}
X_i \leqdef K_i + U_i, \qquad i = 1,\ldots,n.
\end{equation}
Let $\widehat{m}_n$ be any sample median of $X_1,\ldots,X_n$. Both consistency results below concern this uncontaminated Skellam model. The limit in $n$ is taken first, at fixed $(\sigma^2,c)$. In the subsequent limit as $\sigma^2 \to \infty$, $c$ may depend on $\sigma^2$ subject to $|c| \leq c_0$. For fixed $(\sigma^2,c)$, the two median-based estimators can converge in probability to values different from $\mu$ as $n \to \infty$.

\begin{proposition}[Estimator when $\sigma^2 = \lambda_1 + \lambda_2$ is known]\label{prop:known.s.estimator}
Assume that $\sigma^2 > 1/6$ is known and that $|c| \leq c_0 < 1$. Define
\begin{equation}\label{eq:known.s.estimator}
\widehat{\mu}_{n,\sigma^2}^{\scriptscriptstyle(\mathrm{R})} \leqdef \frac{\widehat{m}_n - 1/2}{1 - 1/(6\sigma^2)}.
\end{equation}
Then, for every $\eta > 0$,
\begin{equation}\label{eq:known.s.consistency}
\lim_{\sigma^2\to\infty} \limsup_{n\to\infty} \, \PP\big(\big|\widehat{\mu}_{n,\sigma^2}^{\scriptscriptstyle(\mathrm{R})} - \mu\big| > \eta\big) = 0.
\end{equation}
\end{proposition}

\begin{proof}[Proof of Proposition~\ref{prop:known.s.estimator}]
For fixed $\sigma^2$ and $c$, let $F$ denote the cdf of $X_1$. The cdf $F$ is continuous and strictly increasing at its median $m_{\sigma^2}(c)$. Hence, for every $\eta > 0$,
\[
F(m_{\sigma^2}(c) - \eta) < \frac{1}{2} < F(m_{\sigma^2}(c) + \eta).
\]
By the law of large numbers applied to the empirical cdf $F_n$ at the two fixed points $m_{\sigma^2}(c) - \eta$ and $m_{\sigma^2}(c) + \eta$, the event
\[
F_n(m_{\sigma^2}(c) - \eta) < \frac{1}{2} < F_n(m_{\sigma^2}(c) + \eta)
\]
has probability tending to one. On this event, every sample median belongs to $(m_{\sigma^2}(c) - \eta,m_{\sigma^2}(c) + \eta]$. Since $\eta > 0$ is arbitrary, it follows that
\begin{equation}\label{eq:sample.median.consistent}
\widehat{m}_n \stackrel{\PP}{\longrightarrow} m_{\sigma^2}(c), \qquad n \to \infty.
\end{equation}
By Theorem~\ref{thm:jittered.median},
\[
m_{\sigma^2}(c) - \frac{1}{2} = \mu - \frac{c}{6} + \OO_{c_0}(\sigma^{-2}) = \mu\left(1 - \frac{1}{6\sigma^2}\right) + \OO_{c_0}(\sigma^{-2}),
\]
since $c = \mu/\sigma^2$. Thus
\begin{equation}\label{eq:deterministic.bias.known.s}
\frac{m_{\sigma^2}(c) - 1/2}{1 - 1/(6\sigma^2)} - \mu = \OO_{c_0}(\sigma^{-2}).
\end{equation}
Combining \eqref{eq:sample.median.consistent} and \eqref{eq:deterministic.bias.known.s} proves \eqref{eq:known.s.consistency}.
\end{proof}

\begin{proposition}[Fully robust plug-in estimator when $\sigma^2$ is unknown]\label{prop:unknown.s.estimator}
For $\tau \in (0,1)$, let $\smash{\widehat{Q}_n(\tau)}$ be the empirical $\tau$-quantile of $X_1,\ldots,X_n$ from \eqref{eq:X.i}. Define the interquartile-range estimator of $\sigma^2$
\[
\widehat{\sigma}_n^{2,\scriptscriptstyle(\mathrm{R})} \leqdef \left(\frac{\widehat{Q}_n(3/4) - \widehat{Q}_n(1/4)}{2\Phi^{-1}(3/4)}\right)^2,
\]
and the plug-in location estimator
\begin{equation}\label{eq:unknown.s.estimator}
\widehat{\mu}_n^{\scriptscriptstyle(\mathrm{R})} \leqdef \frac{\widehat{m}_n - 1/2}{1 - 1/\{6\max(\widehat{\sigma}_n^{2,\scriptscriptstyle(\mathrm{R})},1)\}}.
\end{equation}
If $|c| \leq c_0 < 1$, then, for every $\eta > 0$,
\[
\lim_{\sigma^2\to\infty} \limsup_{n\to\infty} \, \PP\left(\left|\widehat{\mu}_n^{\scriptscriptstyle(\mathrm{R})} - \mu\right| > \eta\right) = 0.
\]
\end{proposition}

\begin{remark}
The maximum in \eqref{eq:unknown.s.estimator} replaces the interquartile-range estimator of $\sigma^2$ by $1$ whenever its value falls below $1$. This keeps the denominator at least $5/6$.

For small $\sigma^2$, this truncation can remain active even as $n \to \infty$. For example, suppose that $\sigma^2 = 1/10$. Since $\PP(K = 0) \geq \PP(N_1 = N_2 = 0) = e^{-1/10} > 0.9$, more than $90\,\%$ of the probability mass of $K + U$ lies in $(0,1)$. Both population quartiles therefore lie in $(0,1)$, and their difference is less than $1$. The population value of the variance estimator is obtained by dividing this difference by $2\Phi^{-1}(3/4) \approx 1.349$ and squaring, so it too is less than $1$. By consistency of the empirical quartiles, the probability that the truncation is active tends to one as $n \to \infty$.

For large $\sigma^2$, the proof below shows that the population value of the same estimator is $\sigma^2 + \OO_{c_0}(1)$. Thus, for each sufficiently large $\sigma^2$, this value exceeds $1$, and the probability that the truncation is active tends to zero as $n \to \infty$. This explains why the truncation has no effect in the stated iterated limit.
\end{remark}

\begin{proof}[Proof of Proposition~\ref{prop:unknown.s.estimator}]
Let $Q_{\sigma^2,c}(\tau)$ denote the population $\tau$-quantile of $X = K + U$, so that $Q_{\sigma^2,c}(1/2) = m_{\sigma^2}(c)$. For $A \in \R$, set $x_{\tau,A} \leqdef \mu + \sigma\Phi^{-1}(\tau) + A$, $k_{\tau,A} \leqdef \lceil x_{\tau,A} \rceil - 1$ and $\theta_{\tau,A} \leqdef x_{\tau,A} - k_{\tau,A} \in (0,1]$. Conditioning on $U$ gives
\[
\PP(X \leq x_{\tau,A}) = \theta_{\tau,A} \, \PP(K \leq k_{\tau,A}) + (1 - \theta_{\tau,A}) \, \PP(K \leq k_{\tau,A} - 1).
\]
By Theorem~\ref{thm:cdf.expansion}, and since
\[
\delta_{k_{\tau,A} + 1/2} = \Phi^{-1}(\tau) + \frac{A + 1/2 - \theta_{\tau,A}}{\sigma}, \qquad \delta_{k_{\tau,A} - 1/2} = \Phi^{-1}(\tau) + \frac{A - 1/2 - \theta_{\tau,A}}{\sigma},
\]
Taylor's formula gives, for every fixed $L > 0$ and uniformly over $|A| \leq L$ and $|c| \leq c_0$,
\[
\PP(X \leq x_{\tau,A}) - \tau = \frac{\phi\big(\Phi^{-1}(\tau)\big)}{\sigma}\left\{A - \frac{1}{2} - \frac{c}{6}\big(\{\Phi^{-1}(\tau)\}^2 - 1\big)\right\} + \OO_{L,\tau,c_0}(\sigma^{-2}).
\]
Taking $A = L$ and $A = -L$, with $L > 1/2 + c_0\big|\{\Phi^{-1}(\tau)\}^2 - 1\big|/6$, shows that for all sufficiently large $\sigma$,
\[
\PP(X \leq \mu + \sigma\Phi^{-1}(\tau) - L) < \tau < \PP(X \leq \mu + \sigma\Phi^{-1}(\tau) + L),
\]
uniformly over $|c| \leq c_0$. Thus $A = Q_{\sigma^2,c}(\tau) - \mu - \sigma\Phi^{-1}(\tau)$ satisfies $|A| \leq L$. Substituting this choice of $A$ into the preceding Taylor expansion and using $\PP(X \leq Q_{\sigma^2,c}(\tau)) = \tau$ gives
\[
Q_{\sigma^2,c}(\tau) = \mu + \sigma\Phi^{-1}(\tau) + \frac{1}{2} + \frac{c}{6}\big(\{\Phi^{-1}(\tau)\}^2 - 1\big) + \OO_{\tau,c_0}(\sigma^{-1}).
\]
Since $\Phi^{-1}(1/4) = -\Phi^{-1}(3/4)$, the terms of order one cancel in the difference between the two quartiles, giving
\[
Q_{\sigma^2,c}(3/4) - Q_{\sigma^2,c}(1/4) = 2\sigma\Phi^{-1}(3/4) + \OO_{c_0}(\sigma^{-1}).
\]
Therefore, if
\[
s_{\sigma^2,c}^{2,\scriptscriptstyle(\mathrm{R})} \leqdef \left(\frac{Q_{\sigma^2,c}(3/4) - Q_{\sigma^2,c}(1/4)}{2\Phi^{-1}(3/4)}\right)^2,
\]
then
\[
s_{\sigma^2,c}^{2,\scriptscriptstyle(\mathrm{R})} = \sigma^2 + \OO_{c_0}(1).
\]
For fixed $(\sigma^2,c)$, empirical quantiles are consistent at the population quantiles because the cdf of $X$ is continuous and strictly increasing. Therefore, as $n \to \infty$,
\[
\widehat{Q}_n(1/4) \stackrel{\PP}{\longrightarrow} Q_{\sigma^2,c}(1/4), \qquad
\widehat{Q}_n(3/4) \stackrel{\PP}{\longrightarrow} Q_{\sigma^2,c}(3/4),
\]
and consequently
\[
\widehat{\sigma}_n^{2,\scriptscriptstyle(\mathrm{R})} \stackrel{\PP}{\longrightarrow} s_{\sigma^2,c}^{2,\scriptscriptstyle(\mathrm{R})}.
\]
Define the multiplier in \eqref{eq:unknown.s.estimator} by
\begin{equation}\label{eq:plugin.multiplier}
h(x) \leqdef \frac{1}{1 - 1/\{6\max(x,1)\}}, \qquad x \geq 0.
\end{equation}
For fixed $(\sigma^2,c)$, the preceding convergence and \eqref{eq:sample.median.consistent} imply
\[
\widehat{\mu}_n^{\scriptscriptstyle(\mathrm{R})} \stackrel{\PP}{\longrightarrow} \big(m_{\sigma^2}(c) - 1/2\big)h(s_{\sigma^2,c}^{2,\scriptscriptstyle(\mathrm{R})}), \qquad n \to \infty.
\]
Since $s_{\sigma^2,c}^{2,\scriptscriptstyle(\mathrm{R})} = \sigma^2 + \OO_{c_0}(1)$, the truncation in the definition of $h$ is inactive for all sufficiently large $\sigma$. For $x > 1$, we have $h(x) = 1 + 1/(6x - 1)$, so
\[
h(s_{\sigma^2,c}^{2,\scriptscriptstyle(\mathrm{R})}) = \frac{1}{1 - 1/(6\sigma^2)} + \OO_{c_0}(\sigma^{-4}).
\]
Moreover, Theorem~\ref{thm:jittered.median} gives $m_{\sigma^2}(c) - 1/2 = \OO_{c_0}(\sigma^2)$. Hence
\[
\begin{aligned}
\big(m_{\sigma^2}(c) - 1/2\big)h(s_{\sigma^2,c}^{2,\scriptscriptstyle(\mathrm{R})}) - \mu
&= \left\{\frac{m_{\sigma^2}(c) - 1/2}{1 - 1/(6\sigma^2)} - \mu\right\} + \big(m_{\sigma^2}(c) - 1/2\big)\OO_{c_0}(\sigma^{-4}) \\
&= \OO_{c_0}(\sigma^{-2}),
\end{aligned}
\]
by \eqref{eq:deterministic.bias.known.s}. This proves the desired iterated-limit consistency.
\end{proof}

\begin{remark}\label{rem:breakdown}
The finite-sample replacement breakdown point is the smallest fraction of observations that one can replace by suitably chosen values, keeping the remaining observations fixed, to make the estimator arbitrarily large in absolute value. When $\sigma^2 > 1/6$ is known, the multiplier $\{1 - 1/(6\sigma^2)\}^{-1}$ in \eqref{eq:known.s.estimator} is fixed. Thus replacements can make this estimator arbitrarily large in absolute value only by driving $|\widehat{m}_n - 1/2|$ arbitrarily high. When $\sigma^2$ is unknown, the replacements can also affect the multiplier $h(\widehat{\sigma}_n^{2,\scriptscriptstyle(\mathrm{R})})$ in \eqref{eq:unknown.s.estimator}, since $\widehat{\sigma}_n^{2,\scriptscriptstyle(\mathrm{R})}$ is computed from the sample interquartile range. Although replacing approximately one quarter of the observations can make this range arbitrarily large, \eqref{eq:plugin.multiplier} gives $1 \leq h(x) \leq 6/5$ for every $x \geq 0$. Hence every modified sample satisfies
\[
\big|\widehat{m}_n - 1/2\big| \leq \big|\widehat{\mu}_n^{\scriptscriptstyle(\mathrm{R})}\big| \leq \frac{6}{5}\big|\widehat{m}_n - 1/2\big|.
\]
Thus the median-based estimator for known $\sigma^2$ in \eqref{eq:known.s.estimator} and the plug-in estimator for unknown $\sigma^2$ in \eqref{eq:unknown.s.estimator} both have the same replacement breakdown point as the chosen sample median $\widehat{m}_n$. For the usual median, obtained by averaging the two middle order statistics when $n$ is even, this breakdown point is $\lceil n/2 \rceil/n$ and tends to $1/2$ as $n \to \infty$. Subsections~\ref{subsec:sim.clean} and~\ref{subsec:sim.contaminated} compare the two median-based estimators with the sample mean on clean and contaminated samples, respectively.
\end{remark}

\setcounter{topnumber}{4}
\setcounter{totalnumber}{6}
\setcounter{bottomnumber}{3}
\renewcommand{\topfraction}{0.92}
\renewcommand{\bottomfraction}{0.90}
\renewcommand{\textfraction}{0.06}
\renewcommand{\floatpagefraction}{0.80}
\captionsetup{font=small,skip=4pt,justification=centering}

\section{Simulation study}\label{sec:simulations}

This section assesses the theoretical results and the proposed estimators numerically. Subsection~\ref{subsec:sim.LLT} examines the accuracy of the local limit expansion for the pmf, Subsection~\ref{subsec:sim.CDF} the accuracy of the cdf approximations, and Subsection~\ref{subsec:sim.median} the expansion of the median of the jittered variable $K + U$. Subsections~\ref{subsec:sim.clean} and~\ref{subsec:sim.contaminated} compare the sample mean with the median-based estimators under clean and contaminated samples, respectively.

For the deterministic experiments, we take $c \in \mathcal{C}$ and use the grid
\begin{equation}\label{eq:grid}
\sigma^2 \in \{25, 50, 100, 200, 400, 600, 800, 1000\}, \qquad
\mathcal{C} \leqdef \{-0.8, -0.6, -0.3, 0, 0.3, 0.6, 0.8\},
\end{equation}
which gives $56$ parameter configurations, with $\mu = c\sigma^2$, $\lambda_1 = \sigma^2(1 + c)/2$ and $\lambda_2 = \sigma^2(1 - c)/2$. We compute reference values for the Skellam probabilities from the convolution identity \eqref{eq:diagonal.sum},
\[
p_{\sigma^2,c}(k) = \sum_{j=\max(0,-k)}^{\infty} \PP(N_1 = j + k)\PP(N_2 = j).
\]
For each $k$, we choose the upper truncation limit from Poisson quantiles so that the omitted mass in the convolution sum is at most $10^{-14}$. In Subsections~\ref{subsec:sim.LLT} and~\ref{subsec:sim.CDF}, we suppress the dependence of the pmf ratios and cdfs on $(\sigma^2,c)$.

\subsection{Local limit theorem}\label{subsec:sim.LLT}

\begin{figure}[!htbp]
\centering
\begin{minipage}[c]{0.42\linewidth}
\centering
\captionsetup{type=table}
\small
\setlength{\tabcolsep}{3pt}
\caption{Maximum absolute errors in the pmf ratio.}
\label{tab:local-limit-errors}
\renewcommand{\arraystretch}{0.91}
\begin{tabular}{cccc}
\toprule
$\sigma^2$ & Order 0 & Order 1 & Order 2 \\
\midrule
25 & $0.486505$ & $0.049056$ & $0.014578$ \\
50 & $0.328416$ & $0.023023$ & $0.004383$ \\
100 & $0.242673$ & $0.012442$ & $0.001614$ \\
200 & $0.163947$ & $0.005794$ & $0.000502$ \\
400 & $0.120821$ & $0.003121$ & $0.000190$ \\
600 & $0.095860$ & $0.001984$ & $0.000096$ \\
800 & $0.081778$ & $0.001451$ & $0.000060$ \\
1000 & $0.073397$ & $0.001169$ & $0.000043$ \\
\bottomrule
\end{tabular}

\end{minipage}\hfill
\begin{minipage}[c]{0.56\linewidth}
\centering
\includegraphics[width=\linewidth]{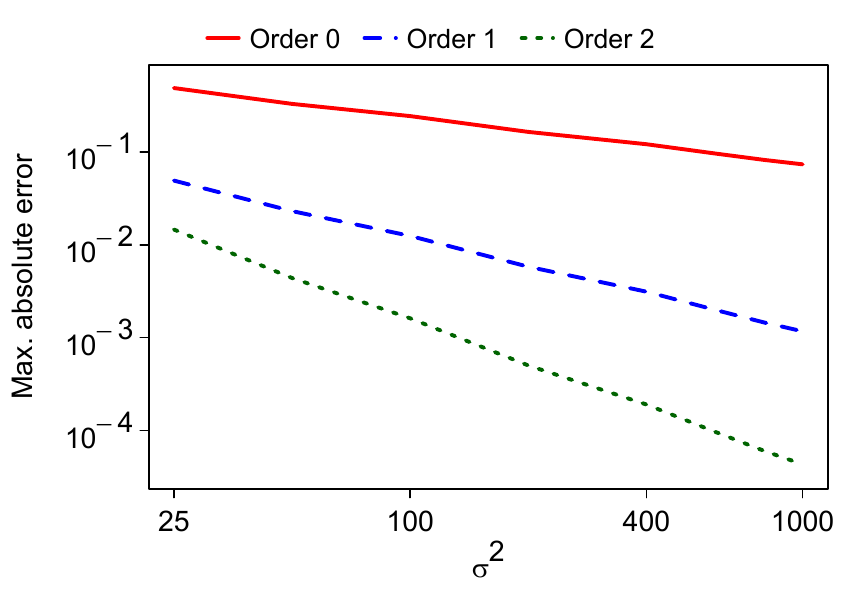}
\caption{Maximum absolute errors in the pmf ratio (log-log scales).}
\label{fig:local-limit-errors}
\end{minipage}
\end{figure}

For each configuration $(\sigma^2,c)$, we evaluate the pmf by convolution over the central region $|\delta_k| \leq 3$, where $\delta_k = (k - \mu)/\sigma$, and compare the reference ratio
\[
R_{\mathrm{exact}}(k) = \frac{p_{\sigma^2,c}(k)}{\sigma^{-1}\phi(\delta_k)}
\]
with the order-$0$, order-$1$ and order-$2$ approximations from Theorem~\ref{thm:LLT.skellam}:
\[
R_0(k) = 1, \qquad
R_1(k) = 1 + \frac{c}{6\sigma}H_3(\delta_k), \qquad
R_2(k) = R_1(k) + \frac{1}{\sigma^2}\left\{\frac{1}{24}H_4(\delta_k) + \frac{c^2}{72}H_6(\delta_k)\right\}.
\]
For each $\sigma^2$, the absolute error is maximized over the integers $k$ with $|\delta_k| \leq 3$, and then over the values of $c$ in the grid:
\[
\max_{c\in\mathcal{C}} \max_{|\delta_k|\leq 3} \left|R_{\mathrm{exact}}(k) - R_q(k)\right|, \qquad q = 0,1,2.
\]
For the six grid values with $\sigma^2 < 729$, the window $|\delta_k| \leq 3$ extends beyond the range $|\delta_k| \leq \sigma^{1/3}$ in Theorem~\ref{thm:LLT.skellam}. The results are reported in Table~\ref{tab:local-limit-errors} and Figure~\ref{fig:local-limit-errors}.

Table~\ref{tab:local-limit-errors} and Figure~\ref{fig:local-limit-errors} show that the maximum absolute error decreases at every order as $\sigma^2$ increases over the grid. At each of the eight variances, the maximum is smaller at order~$1$ than at order~$0$ and smaller again at order~$2$. For $\sigma^2 = 100$, the error drops from $0.2427$ at order~$0$ to $0.0124$ at order~$1$ and to $0.0016$ at order~$2$; for $\sigma^2 = 1000$, it drops from $0.0734$ to $0.0012$ and then to $4.3 \times 10^{-5}$.

The case $c = 0$ provides an additional check on the implementation (not displayed here). The $\sigma^{-1}$ term vanishes in the local expansion \eqref{eq:LLT.ratio}, so $R_1 = R_0$ and the order-$0$ and order-$1$ errors coincide, which the computations confirm. The order-$2$ correction, however, remains effective: for $c = 0$, the maximum error decreases from $1.2 \times 10^{-2}$ (orders~$0$ and~$1$) to $5.8 \times 10^{-5}$ (order~$2$) when $\sigma^2 = 100$, and from $1.2 \times 10^{-3}$ to $5.1 \times 10^{-7}$ when $\sigma^2 = 1000$.

\subsection{Cumulative distribution function approximation}\label{subsec:sim.CDF}

We keep the grid of $(\sigma^2,c)$ values from \eqref{eq:grid} and consider the integers $a$ in the central region $|\delta_{a + 1/2}| \leq 3$. The reference cdf $\PP(K \leq a)$ is obtained by summing the probabilities computed by convolution, starting at $\lfloor\mu - 10\sigma\rfloor$. Repeating the computation with the lower bound $\lfloor\mu - 15\sigma\rfloor$ changes the results by less than $1.2 \times 10^{-16}$ over all configurations, which is negligible relative to the errors studied below.

\begin{figure}[!htbp]
\centering
\includegraphics[width=0.60\linewidth]{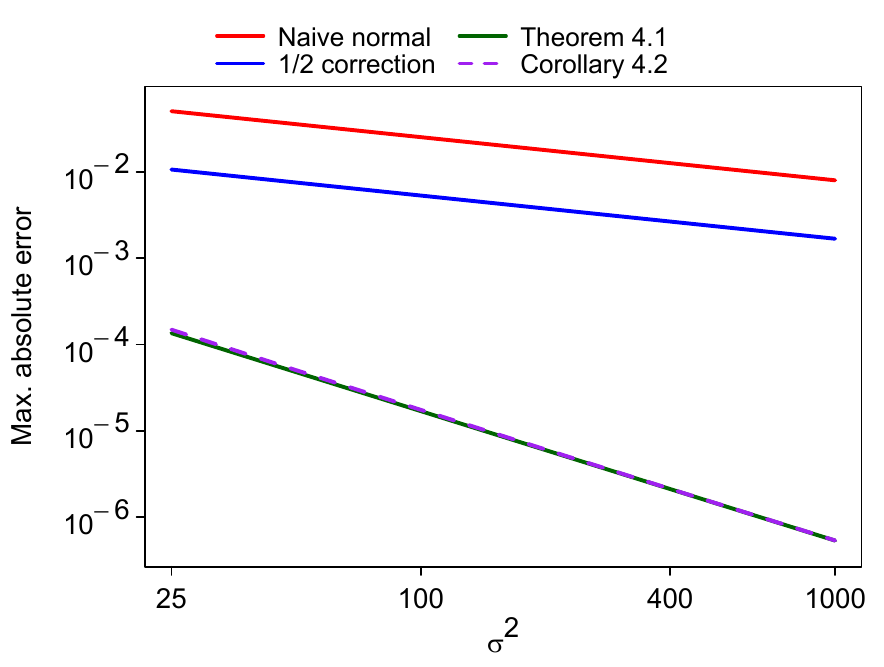}
\caption{Maximum absolute cdf errors (log-log scales).}
\label{fig:cdf-max-errors}
\end{figure}

We compare the reference cdf with four approximations:
\begin{itemize}[noitemsep]
\item the naive normal approximation, $F_{\mathrm{N}}(a) = \Phi(\delta_a)$;
\item the half-integer continuity correction, $F_{1/2}(a) = \Phi(\delta_{a + 1/2})$;
\item the direct expansion $F_{\mathrm{Th}}(a)$, obtained by retaining the explicit terms of~\eqref{eq:cdf.lower.expansion} in Theorem~\ref{thm:cdf.expansion};
\item the refined correction~\eqref{eq:cc.cdf} of Corollary~\ref{cor:refined.continuity.correction}, $F_{\mathrm{refined}}(a) = \Phi\big(\delta_{a + 1 - \chi_{\sigma^2}^{\star} (a + 1)}\big)$.
\end{itemize}
Denote any one of these four approximations by $F_{\mathrm{approx}}$. Its maximum absolute error over the integers $a$ in the central region and the values of $c$ in the grid is
\[
\max_{c\in\mathcal{C}} \max_{|\delta_{a + 1/2}|\leq 3} \left|\PP(K \leq a) - F_{\mathrm{approx}}(a)\right|.
\]
The results are reported in Table~\ref{tab:cdf-errors} and Figure~\ref{fig:cdf-max-errors}.

\begin{table}[!htbp]
\centering
\small
\caption{Maximum absolute errors of the four cdf approximations.}
\label{tab:cdf-errors}
\renewcommand{\arraystretch}{0.91}
\begin{tabular}{ccccc}
\toprule
$\sigma^2$ & Naive normal & $1/2$ correction & Theorem~\ref{thm:cdf.expansion} & Corollary~\ref{cor:refined.continuity.correction} \\
\midrule
25 & $0.050477469$ & $0.010649632$ & $1.355187 \times 10^{-4}$ & $1.488166 \times 10^{-4}$ \\
50 & $0.035713418$ & $0.007527429$ & $4.792780 \times 10^{-5}$ & $5.050479 \times 10^{-5}$ \\
100 & $0.025259937$ & $0.005321131$ & $1.694945 \times 10^{-5}$ & $1.752456 \times 10^{-5}$ \\
200 & $0.017863767$ & $0.003761966$ & $5.993474 \times 10^{-6}$ & $6.091591 \times 10^{-6}$ \\
400 & $0.012632387$ & $0.002659869$ & $2.119193 \times 10^{-6}$ & $2.129128 \times 10^{-6}$ \\
600 & $0.010314515$ & $0.002171706$ & $1.153576 \times 10^{-6}$ & $1.158190 \times 10^{-6}$ \\
800 & $0.008932725$ & $0.001880722$ & $7.492806 \times 10^{-7}$ & $7.522630 \times 10^{-7}$ \\
1000 & $0.007989722$ & $0.001682153$ & $5.361463 \times 10^{-7}$ & $5.382741 \times 10^{-7}$ \\
\bottomrule
\end{tabular}

\end{table}

Table~\ref{tab:cdf-errors} and Figure~\ref{fig:cdf-max-errors} reveal three levels of accuracy. The half-integer correction markedly reduces the error of the naive normal approximation: for $\sigma^2 = 100$, the error drops from $2.53 \times 10^{-2}$ to $5.32 \times 10^{-3}$, an improvement by a factor of about $4.75$. At this variance, the errors of the direct expansion and the refined correction are $1.69 \times 10^{-5}$ and $1.75 \times 10^{-5}$, respectively, both smaller than the error of the half-integer correction by a factor exceeding $300$. All four maximum errors decrease as $\sigma^2$ increases over the grid. For the cdf approximation $F_{\mathrm{Th}}$ in \eqref{eq:cdf.lower.expansion}, the maximum absolute error drops from $1.36 \times 10^{-4}$ at $\sigma^2 = 25$ to $5.36 \times 10^{-7}$ at $\sigma^2 = 1000$. The maximum errors of the direct expansion and the refined correction both decrease at a rate consistent with their $\OO(\sigma^{-3})$ remainders. They are also close numerically, differing by about $0.4\,\%$ at $\sigma^2 = 1000$.

\subsection{Median of the jittered distribution}\label{subsec:sim.median}

For each $(\sigma^2,c)$ in the grid \eqref{eq:grid}, let $m_{\sigma^2}(c)$ denote the median of $K + U$, where $U \sim \Unif(0,1)$ is independent of $K$. To compute this median, we first approximate the masses $\PP(K = k)$ by truncating the convolution sum in \eqref{eq:diagonal.sum}. We then form their cumulative sums starting at $k = \lfloor \mu - 10\sigma \rfloor$ and identify the integer $r$ such that $\PP(K \leq r - 1) < 1/2 \leq \PP(K \leq r)$. As in the proof of Theorem~\ref{thm:jittered.median}, the cdf of $K + U$ is linear on $[r,r + 1]$ and satisfies
\[
\PP(K + U \leq r + \theta) = \PP(K \leq r - 1) + \theta \, \PP(K = r), \qquad 0 \leq \theta \leq 1.
\]
The median therefore lies in $(r,r + 1]$. Setting the left-hand side equal to $1/2$ gives
\[
\theta = \{1/2 - \PP(K \leq r - 1)\}/\PP(K = r),
\]
and hence the numerical median $m_{\sigma^2}(c) = r + \theta$.

\begin{figure}[!htbp]
\centering
\begin{minipage}[c]{0.40\linewidth}
\centering
\captionsetup{type=table}
\small
\setlength{\tabcolsep}{3pt}
\caption{Maximum absolute scaled median residual.}
\label{tab:median-scaled-residual}
\renewcommand{\arraystretch}{0.91}
\begin{tabular}{cc}
\toprule
$\sigma^2$ & $\max_{c\in\mathcal{C}} |R_{\sigma^2}(c)|$ \\
\midrule
25 & $0.02591549$ \\
50 & $0.01056920$ \\
100 & $0.01046982$ \\
200 & $0.01042010$ \\
400 & $0.01039524$ \\
600 & $0.01038695$ \\
800 & $0.01038280$ \\
1000 & $0.01038032$ \\
\bottomrule
\end{tabular}

\end{minipage}\hfill
\begin{minipage}[c]{0.53\linewidth}
\centering
\includegraphics[width=\linewidth]{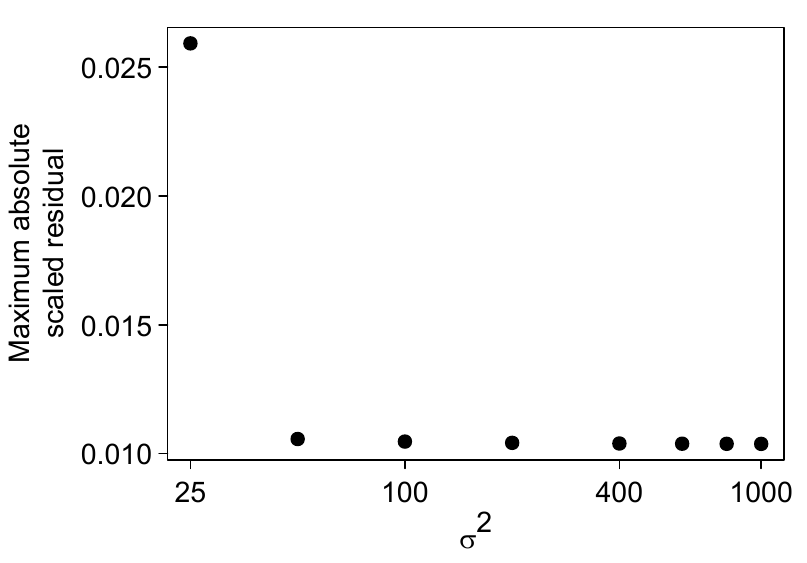}
\caption{Maximum absolute scaled median residual at the eight grid values of $\sigma^2$.}
\label{fig:median-max-scaled-residual}
\end{minipage}
\end{figure}

To assess the approximation $\mu + 1/2 - c/6$ in Theorem~\ref{thm:jittered.median}, we compare it with this numerical median through the scaled residual
\[
R_{\sigma^2}(c) = \sigma^2\left\{m_{\sigma^2}(c) - \mu - \frac{1}{2} + \frac{c}{6}\right\}.
\]
The $\OO_{c_0}(\sigma^{-2})$ remainder in~\eqref{eq:median.asymptotic} predicts that $R_{\sigma^2}(c)$ remains bounded as $\sigma^2$ increases. For each $\sigma^2$, Table~\ref{tab:median-scaled-residual} and Figure~\ref{fig:median-max-scaled-residual} report $\max_{c\in\mathcal{C}} |R_{\sigma^2}(c)|$.

On the grid, the largest absolute scaled residual is $0.0259$ at $\sigma^2 = 25$, attained at $c = \pm 0.3$. For these two configurations, the mean is $\mu = c\sigma^2 = \pm 7.5$, whereas $\mu$ is an integer for each of the other $54$ configurations. At each of the seven remaining grid variances, the maximum is between $0.0103$ and $0.0106$ and is attained at $c = \pm 0.8$. The scaled residual is sensitive to the fractional part of $\mu$. For $c = 0.8$, increasing $\sigma^2$ from $1000$ to $1000.625$ moves $\mu$ from $800$ to $800.5$ and changes the scaled residual from $0.01038$ to $-0.02963$. The uniform $\OO_{c_0}(\sigma^{-2})$ remainder in Theorem~\ref{thm:jittered.median} allows such variation in the scaled residual.

For $c = 0$ (not displayed here), the absolute difference between the computed median and the exact value $m_{\sigma^2}(0) = 1/2$ from Remark~\ref{rem:median.interpretation} is less than $10^{-13}$ at all eight grid variances. For $(\sigma^2,c) = (100,0.8)$, the computed median is $80.366771$, compared with $\mu + 1/2 - 0.8/6 = 80.366667$ (a difference of about $1.05 \times 10^{-4}$); for $\sigma^2 = 1000$, it is $800.366677$ compared with $800.366667$ (a difference of about $1.04 \times 10^{-5}$). Finally, repeating the computations with truncation windows $\mu \pm 10\sigma$ and $\mu \pm 15\sigma$ gives the same medians to numerical precision in all $56$ configurations.

\subsection{Robust estimation under clean samples}\label{subsec:sim.clean}

For each $(\sigma^2,c)$ in the grid \eqref{eq:grid} and each $n \in \{50, 100, 250, 500, 1000\}$, which gives $280$ configurations, we generate $B = 5000$ independent samples of size $n$. In each sample, we draw independent $N_{1,i} \sim \Pois(\lambda_1)$, $N_{2,i} \sim \Pois(\lambda_2)$ and $U_i \sim \Unif(0,1)$ for $i = 1,\ldots,n$, then set $K_i = N_{1,i} - N_{2,i}$ and $X_i = K_i + U_i$. We compare three estimators of $\mu = \lambda_1 - \lambda_2$:
\begin{itemize}[noitemsep]
\item the sample mean $\overline{K}_n = n^{-1}\sum_{i=1}^{n}K_i$;
\item the median-based estimator~\eqref{eq:known.s.estimator} when $\sigma^2$ is known, where $\widehat{m}_n$ is the average of the two middle order statistics of the $X_i$;
\item the plug-in version~\eqref{eq:unknown.s.estimator} when $\sigma^2$ is unknown, with the interquartile-range estimator $\widehat{\sigma}_n^{2,\scriptscriptstyle(\mathrm{R})}$ of $\sigma^2$ from Proposition~\ref{prop:unknown.s.estimator}, using the left inverse of the empirical cdf for the two quartiles.
\end{itemize}
\begin{figure}[!htbp]
\centering
\begin{minipage}[c]{0.592\linewidth}
\centering
\captionsetup{type=table}
\footnotesize
\setlength{\tabcolsep}{1.85pt}
\caption{Clean-sample performance ($\sigma^2 = 100$, $c = 0.6$).}
\label{tab:clean-estimation}
\renewcommand{\arraystretch}{0.91}
\begin{tabular}{clrrrr}
\toprule
$n$ & Estimator & Bias & Variance & MAE & RMSE \\
\midrule
50 & Sample mean & $-0.001$ & $2.009$ & $1.133$ & $1.417$ \\
50 & Median-based, known $\sigma^2$ & $0.013$ & $3.065$ & $1.392$ & $1.751$ \\
50 & Median-based, plug-in & $0.023$ & $3.068$ & $1.393$ & $1.751$ \\
\addlinespace
100 & Sample mean & $-0.021$ & $1.055$ & $0.815$ & $1.027$ \\
100 & Median-based, known $\sigma^2$ & $-0.002$ & $1.633$ & $1.020$ & $1.278$ \\
100 & Median-based, plug-in & $0.002$ & $1.633$ & $1.020$ & $1.278$ \\
\addlinespace
250 & Sample mean & $0.000$ & $0.395$ & $0.503$ & $0.628$ \\
250 & Median-based, known $\sigma^2$ & $0.005$ & $0.618$ & $0.626$ & $0.786$ \\
250 & Median-based, plug-in & $0.006$ & $0.618$ & $0.626$ & $0.786$ \\
\addlinespace
500 & Sample mean & $-0.003$ & $0.196$ & $0.353$ & $0.443$ \\
500 & Median-based, known $\sigma^2$ & $-0.004$ & $0.311$ & $0.445$ & $0.557$ \\
500 & Median-based, plug-in & $-0.003$ & $0.310$ & $0.445$ & $0.557$ \\
\addlinespace
1000 & Sample mean & $0.004$ & $0.104$ & $0.258$ & $0.323$ \\
1000 & Median-based, known $\sigma^2$ & $0.005$ & $0.161$ & $0.320$ & $0.401$ \\
1000 & Median-based, plug-in & $0.005$ & $0.161$ & $0.320$ & $0.401$ \\
\bottomrule
\end{tabular}

\end{minipage}\hfill
\begin{minipage}[c]{0.40\linewidth}
\centering
\includegraphics[width=\linewidth]{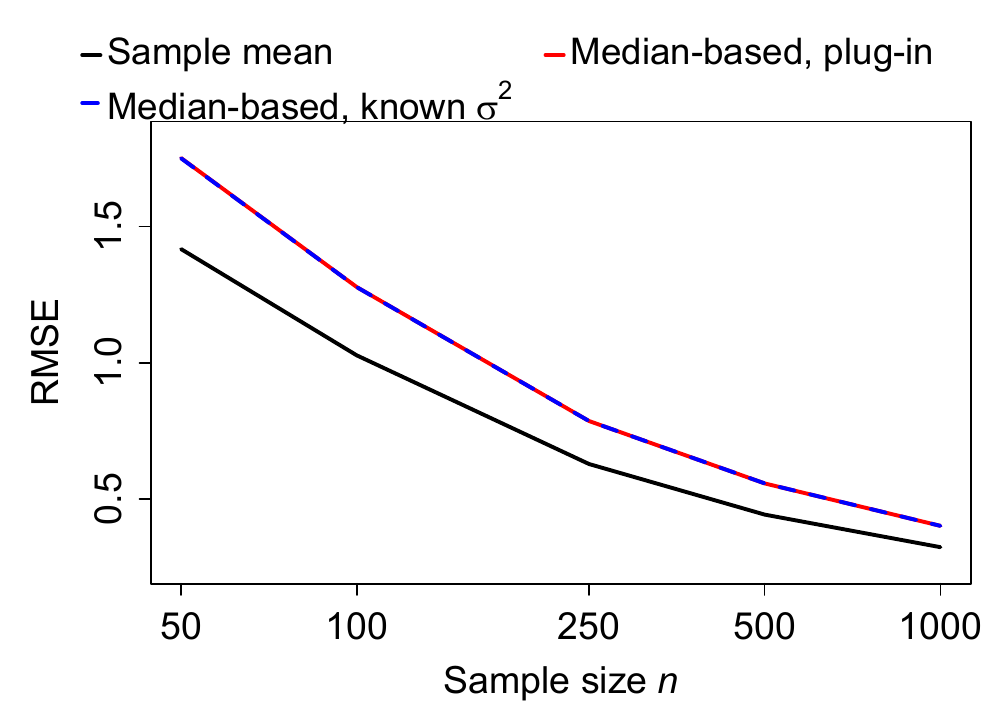}
\caption{Clean-sample RMSE versus $n$ ($\sigma^2 = 100$, $c = 0.6$).}
\label{fig:clean-rmse}
\end{minipage}
\end{figure}

For a generic estimator $\widehat{\mu}$, we report the Monte Carlo bias, variance, mean absolute error (MAE) and root mean squared error (RMSE): \vspace{-3mm}
\[
\mathrm{Bias} = \overline{\widehat{\mu}} - \mu, \qquad
\mathrm{Variance} = \frac{1}{B - 1}\sum_{b=1}^{B}\big(\widehat{\mu}^{(b)} - \overline{\widehat{\mu}}\big)^2, \vspace{-3mm}
\]
\[
\mathrm{MAE} = \frac{1}{B}\sum_{b=1}^{B}\big|\widehat{\mu}^{(b)} - \mu\big|, \qquad
\mathrm{RMSE} = \Big\{\frac{1}{B}\sum_{b=1}^{B}\big(\widehat{\mu}^{(b)} - \mu\big)^2\Big\}^{1/2},
\]
where $\overline{\widehat{\mu}} = \smash[b]{\frac{1}{B}}\sum_{b=1}^{B}\widehat{\mu}^{(b)}$. All estimates were finite. Over the $280$ configurations, the average ratio of the simulated variance of $\overline{K}_n$ to its true variance $\sigma^2/n$ is $1.002$, and its average simulated bias is $2.93 \times 10^{-3}$.
\enlargethispage{-1.238pt}

Table~\ref{tab:clean-estimation} and Figure~\ref{fig:clean-rmse} show the results for $(\sigma^2,c) = (100,0.6)$, for which $\mu = 60$. As $n$ increases from $50$ to $1000$, the RMSE decreases from $1.42$ to $0.32$ for the sample mean and from $1.75$ to $0.40$ for the estimator with known $\sigma^2$. All biases in the table are below $0.024$ in absolute value, and the two median-based estimators have nearly identical RMSEs at each sample size. For the estimator of $\sigma^2$, the Monte Carlo mean goes from $101.90$ to $99.98$ (true Skellam variance $100$) and the RMSE from $33.52$ to $7.46$. The sample mean has the smallest simulated variance, MAE and RMSE in all $280$ clean-sample configurations.

\subsection{Robustness under contamination}\label{subsec:sim.contaminated}

We use the grid \eqref{eq:grid}, $B = 5000$ replications and nominal contamination fractions $\e \in \{0, 0.01, 0.05, 0.10, 0.20\}$. For $\e > 0$, we select $n_{\mathrm{out}} = \max\{1,\mathrm{round}(\e n)\}$ indices uniformly without replacement in each replication, rounding ties to the nearest even integer. For $\e = 0$, both mechanisms use the same clean samples ($n_{\mathrm{out}} = 0$), generated independently of those in Subsection~\ref{subsec:sim.clean}. The fraction replaced is $n_{\mathrm{out}}/n$. We use two replacement mechanisms.
\begin{itemize}[noitemsep]
\item \emph{deterministic}: $k_{\mathrm{out}} = \mathrm{round}(\mu + 10\sigma)$;
\item \emph{shifted Skellam}: $K^{\star} + \mathrm{round}(10\sigma)$, where $K^{\star} \sim \Sk(\lambda_1,\lambda_2)$ is drawn independently for each replacement and is independent of the sample.
\end{itemize}
Under both mechanisms, the mean displacement of a replaced observation is within $1/2$ of $10\sigma$ because of rounding. Let $\smash[t]{\widetilde{K}_i}$ denote the observation after contamination, so that $\smash[t]{\widetilde{K}_i} = K_i$ for each unselected index $i$. The sample mean is $n^{-1}\sum_{i=1}^{n}\widetilde{K}_i$, and the two median-based estimators use the jittered observations $\smash[t]{\widetilde{K}_i} + U_i$ with independent $U_i \sim \Unif(0,1)$ as in Subsection~\ref{subsec:sim.clean}. All three estimators target the clean mean $\mu$.

\begin{figure}[!htbp]
\centering
\includegraphics[width=0.49\linewidth]{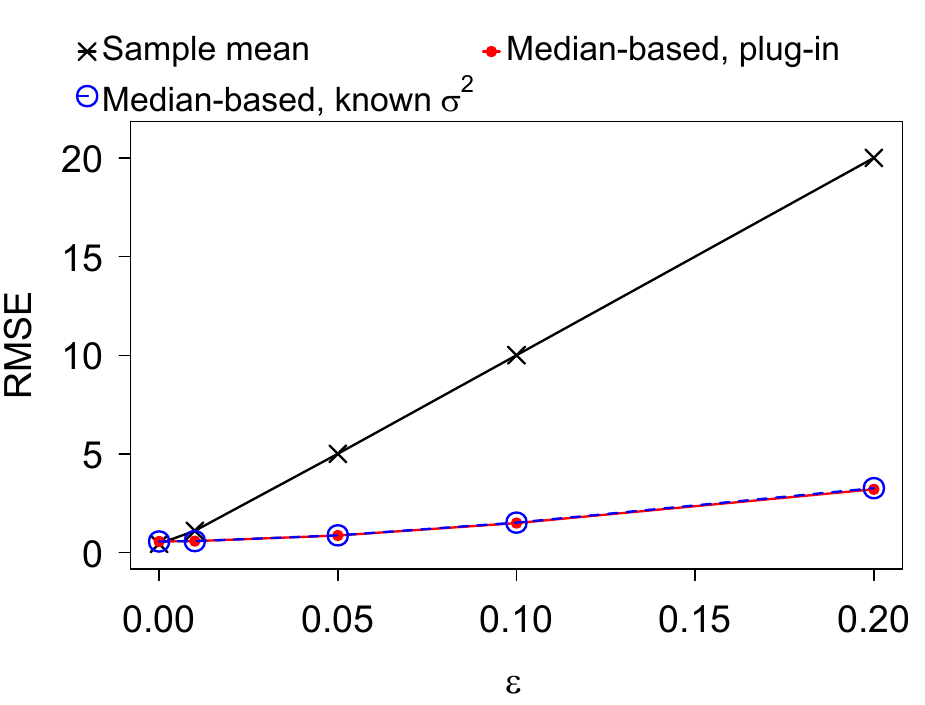}\hfill
\includegraphics[width=0.49\linewidth]{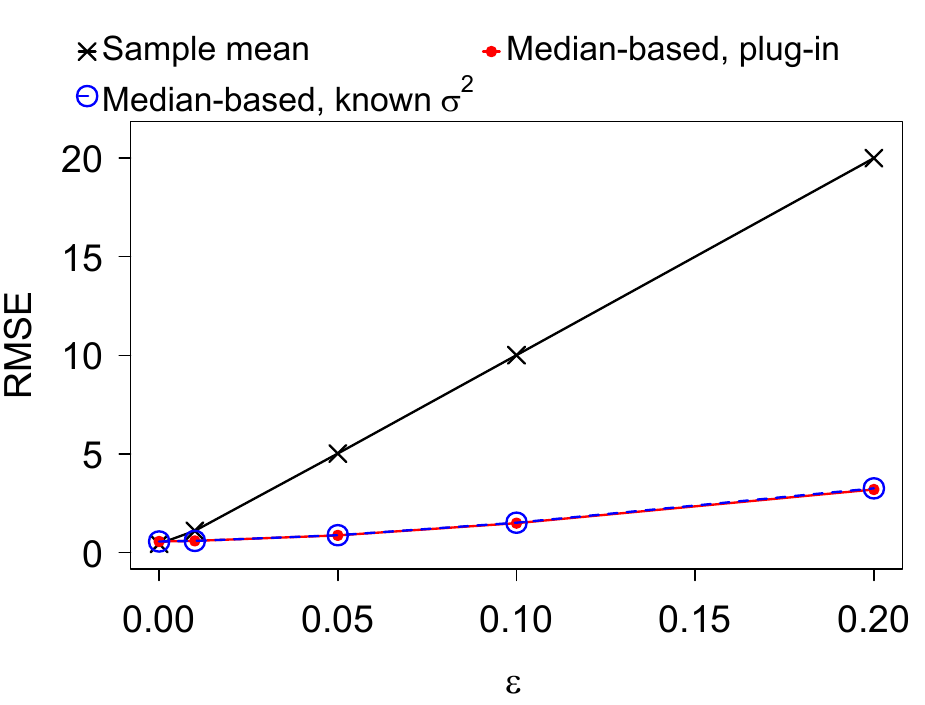}
\caption{RMSE under deterministic (left) and shifted-Skellam (right) contamination for $(\sigma^2,c,n) = (100,0.6,500)$.}
\label{fig:contamination}
\end{figure}

In Figure~\ref{fig:contamination}, $\mu = 60$, $\sigma = 10$ and $k_{\mathrm{out}} = 160$. For the shared clean baseline, the RMSEs of the sample mean, the estimator with known $\sigma^2$ and the plug-in estimator are $0.446$, $0.563$ and $0.563$, respectively. Under deterministic contamination, they increase to $5.01$, $0.87$ and $0.87$ at $5\,\%$, and to $20.01$, $3.27$ and $3.21$ at $20\,\%$. The sample mean has bias $(n_{\mathrm{out}}/n)(k_{\mathrm{out}} - \mu)$, which gives $5$ and $20$ at these two fractions. The shifted-Skellam mechanism gives similar RMSEs. At both contamination fractions, the two median-based estimators therefore estimate the clean mean with substantially smaller RMSE than the sample mean in this example.

At $\e\in \{0.05,0.20\}$, Table~\ref{tab:deterioration_rmse} reports, for each estimator, the arithmetic mean over the $280$ configurations of the ratio of its contaminated-sample RMSE to its clean-sample RMSE.

\begin{table}[H]
\centering
\small
\caption{Mean contaminated-to-clean RMSE ratios over $280$ configurations.}
\label{tab:deterioration_rmse}
\begin{tabular}{lcccc}
\toprule
Mechanism & $\e$ & Sample mean & Median-based, known $\sigma^2$ & Median-based, plug-in \\
\midrule
Deterministic & $0.05$ & $8.561$ & $1.407$ & $1.407$ \\
Deterministic & $0.20$ & $34.763$ & $4.607$ & $4.602$ \\
Shifted Skellam & $0.05$ & $8.565$ & $1.407$ & $1.407$ \\
Shifted Skellam & $0.20$ & $34.769$ & $4.609$ & $4.604$ \\
\bottomrule
\end{tabular}

\end{table}

At a nominal contamination fraction of $5\,\%$, the average RMSE ratio is about $8.6$ for the sample mean and $1.4$ for both median-based estimators. At $20\,\%$, the corresponding ratios are about $34.8$ and $4.6$. The two mechanisms give similar results, and the plug-in estimator performs much like the estimator with known $\sigma^2$. Compared with the sample mean, the plug-in estimator thus trades some efficiency under the clean model (Subsection~\ref{subsec:sim.clean}) for a substantially smaller average relative increase in RMSE under contamination.

\section{Summary and outlook}\label{sec:summary.outlook}

This paper developed a set of elementary asymptotic tools for the Skellam distribution in the regime where $\sigma^2 = \lambda_1 + \lambda_2$ is large and $c = (\lambda_1 - \lambda_2)/\sigma^2$ remains in a compact subset of $(-1,1)$. First, a local limit expansion was obtained for the pmf, with correction terms expressed through Hermite polynomials and with the normal density chosen to match the mean and variance. The proof used Stirling's formula, Taylor expansions, elementary exponential bounds and a Riemann-sum argument. Second, this local approximation was summed to obtain a cdf expansion with uniform absolute error over all integer thresholds and a refined continuity correction for bounded standardized thresholds. Third, for an independent $U \sim \Unif(0,1)$, the median of the jittered variable $K + U$ was shown to satisfy
\[
\Med(K + U) = \mu + \frac{1}{2} - \frac{c}{6} + \OO_{c_0}(\sigma^{-2}), \qquad \mu = \lambda_1 - \lambda_2.
\]
This expansion motivated median-based estimators of the difference parameter $\mu$. The simulation study in Section~\ref{sec:simulations} supported the improvement brought by the higher-order local and cdf corrections, found small scaled median residuals over the parameter grid, and illustrated the expected trade-off between efficiency under the clean model and robustness under contamination.

Several questions remain open. First, it would be useful to obtain relative error bounds for $\PP(K \geq a)$ when $\delta_a \to \infty$ and for $\PP(K \leq a)$ when $\delta_a \to -\infty$. Related questions are how far the refined continuity correction remains accurate beyond bounded standardized thresholds and whether the local expansion can be sharpened in moderate-deviation regimes. Although the local expansion \eqref{eq:LLT.ratio} in Theorem~\ref{thm:LLT.skellam} holds uniformly for $|\delta_k| \leq \sigma^{1/3}$, the bound on the remainder gives only $\OO_{c_0}(1)$ when $|\delta_k|$ is of order $\sigma^{1/3}$.

Second, the present analysis focuses on the difference parameter $\mu$; a natural next step is to develop robust joint procedures for $(\lambda_1,\lambda_2)$ or, equivalently, for $(\mu,\sigma^2)$, together with confidence intervals that remain stable under contamination.

Third, the jittering device makes the median analytically tractable. Other smoothing distributions could lead to different bias corrections and possibly better finite-sample behavior, although this would likely come at the cost of additional analytical complications.

Fourth, the bivariate Skellam models studied by \citet{genest2014bivariate} and \citet{aissaoui2017second}, together with the multivariate Poisson-Skellam construction of \citet{akpoue2017some}, raise similar questions about continuity corrections, medians and robust estimation, but with additional dependence parameters.

Fifth, it would be interesting to study the influence functions of the proposed estimators and determine whether either estimator is asymptotically minimax for estimating $\mu$ under local contamination.

\appendix

\section{Reproducibility}\label{app:reproducibility}

The \textsf{R} script used to run the numerical experiments and generate the tables and figures in Section~\ref{sec:simulations} is available at \href{https://github.com/Mahuzondenakpo/Skellam}{https://github.com/Mahuzondenakpo/Skellam}. Its output also allows readers to verify every numerical claim in that section.

\section*{Statement of AI use}
\addcontentsline{toc}{section}{Statement of AI use}

ChatGPT 5.5 Sol and ChatGPT 6.2 Astra assisted with some of the mathematical derivations, some of the exposition and the writing of some parts of the \textsf{R} script. We completely reworked the AI suggestions and take full responsibility for the final manuscript.

\section*{Funding}
\addcontentsline{toc}{section}{Funding}

F.\ O.\ is supported by the Natural Sciences and Engineering Research Council of Canada (RGPIN-2026-04471, DGECR-2026-00449).

\section*{References}
\addcontentsline{toc}{section}{References}

\setlength{\bibsep}{0pt plus 0ex}

\bibliographystyle{plainnat}
\bibliography{bib}

\end{document}